\documentclass[10pt,a4paper]{amsart}
\usepackage[T1]{fontenc}
\usepackage[english]{babel}
\usepackage{amsmath}
\usepackage{amsfonts}
\usepackage{amssymb}
\usepackage{graphicx}
\usepackage{lmodern}
\usepackage{kpfonts}
\usepackage{xcolor}
\usepackage{url}
\usepackage[pdftex]{hyperref}
\usepackage{tikz,tikz-cd}
\usepackage{comment}

\makeatletter
\newtheorem*{rep@theorem}{\rep@title}
\newcommand{\newreptheorem}[2]{%
	\newenvironment{rep#1}[1]{%
		\def\rep@title{#2 \ref{##1}}%
		\begin{rep@theorem}}%
		{\end{rep@theorem}}}
\makeatother

\newtheorem{theorem}{Theorem}[subsection]
\newtheorem*{theorem*}{Theorem}
\newtheorem{corollary}[theorem]{Corollary}
\newtheorem*{corollary*}{Corollary}
\newtheorem{proposition}[theorem]{Proposition}
\newtheorem{lemma}[theorem]{Lemma}

\newtheorem{theoremABC}{Theorem}
\newreptheorem{theoremABC}{Theorem}
\newtheorem{propositionABC}[theoremABC]{Proposition}
\newreptheorem{propositionABC}{Proposition}

\newreptheorem{corollaryABC}{Corollary}

\theoremstyle{definition}
\newtheorem{definition}[theorem]{Definition}

\theoremstyle{remark}

\theoremstyle{remark}
\newtheorem{remark}[theorem]{Remark}

\numberwithin{equation}{section}

\renewcommand{\leq}{\leqslant}
\renewcommand{\geq}{\geqslant}
\renewcommand{\le}{\leqslant}
\renewcommand{\ge}{\geqslant}
\newcommand{\R}{\mathbb{R}}

\newcommand{\scal}[2]{\langle {#1} , {#2} \rangle}
\newcommand{\pr}[1]{\left\langle #1 \right\rangle}

\DeclareMathOperator{\trace}{trace}

\newcommand{\Scal}{\mathrm{Scal}}
\newcommand{\Ric}{\mathrm{Ric}}
\renewcommand{\sec}{\mathrm{sec}}
\newcommand{\grass}{\mathrm{Gr}}

\renewcommand{\H}{\mathbf{H}}
\newcommand{\hyp}{\H}
\newcommand{\Hpq}{\H^{p,q}}
\newcommand{\Ta}{\mathbf{T}}
\newcommand{\No}{\mathbf{N}}
\newcommand{\E}{\mathbf{E}}
\newcommand{\II}{\mathrm{II}}
\newcommand{\sff}{\II}
\newcommand{\V}{\mathbf{V}}
\newcommand{\sph}{\mathbf{S}}

\newcommand{\SL}{\mathsf{SL}}

\newcommand{\SO}{\mathsf{SO}}
\newcommand{\SOpq}{\SO(p,q+1)}

\newcommand{\gt}[2]{g_\Ta\!\left({#1},{#2}\right)}
\newcommand{\gn}[2]{g_\No\!\left({#1},{#2}\right)}

\newcommand{\nb}{{\bar{\nabla}}}
\newcommand{\nt}{\nabla^\Ta}

\newcommand{\nn}{\nabla^\No}

\newcommand{\Rb}{\bar{R}}
\newcommand{\Rt}{R^\Ta}

\newcommand{\Rn}{R^\No}

\newif\ifshowcomments
\showcommentstrue
\newcommand{\am}[1]{\ifshowcomments\footnote{\textcolor{magenta}{ Alex : #1}}\fi}
\newcommand{\et}[1]{\ifshowcomments\footnote{\textcolor{cyan}{ Enrico : #1}}\fi}

\title[Curvature of maximal submanifolds and hyperbolic affine hyperspheres]{Ricci curvature of maximal submanifolds in pseudo-hyperbolic spaces and of hyperbolic affine hyperspheres in affine spaces}
\author[A. Moriani, N. Rungi, E. Trebeschi]{Alex Moriani \and Nicholas Rungi \and Enrico Trebeschi}

\address{Alex Moriani: Dipartimento di Matematica \emph{Giuseppe Peano}, Università degli Studi di Torino, Via Carlo Alberto 10, 10123 Turin, Italy}
\email{Alex.Moriani@unito.it}
\address{Nicholas Rungi: Instituto de Ciencias Matemáticas (CSIC-UAM-UC3M-UCM), Nicolás Cabrera 13--15, Cantoblanco, 28049 Madrid, Spain}
\email{nicholas.rungi@icmat.es}
\address{Enrico Trebeschi: Laboratoire \emph{Jean Alexandre Dieudonné}, Université Côte d'Azur, Parc Valrose, 28 avenue Valrose, 06000 Nice, France}
\email{Enrico.Trebeschi@univ-cotedazur.fr}

\begin{document}
	
	\begin{abstract}
In the present paper, we study the Ricci curvature and rigidity properties of complete space-like maximal $p$-submanifolds in signature $(p,q)$ pseudo-hyperbolic space. We prove that their Ricci tensor is non-positive, together with a structure theorem: they split intrinsically as the product of a Ricci-negative submanifold and a copy of the Euclidean space. The flat slices are tangent to the kernel of the Ricci tensor, and we further characterise them in terms of their extrinsic geometry, and we bound the dimension of the kernel of the Ricci tensor in terms of $p$ and $q$. Finally, we extend our approach to complete hyperbolic affine hyper-spheres, refining Calabi's classical non-positivity theorem by proving an analogous isometric splitting of the Blaschke metric into a Euclidean factor and a factor with negative-definite Ricci tensor. This splitting is moreover shown to be a Calabi product.
        \end{abstract}
	
	\maketitle
	\tableofcontents
	%Introduction
	\section{Introduction}
\noindent The study of minimal submanifolds, and their geometric properties, is a classical topic in differential geometry. In a non-positively curved Riemannian manifold, Gauss equation provides an upper bound on the Ricci curvature of minimal submanifolds. In contrast, in the pseudo-Riemannian setting of signature $(p,q)$, Gauss equation only provides a lower bound on the Ricci curvature of maximal space-like $p$-submanifolds. The present work addresses the problem of obtaining upper curvature bounds for complete maximal $p$-submanifolds in pseudo-hyperbolic space of signature $(p,q)$, for $p\geq 2$ and $q\geq 1$. %In this setting, Gauss equation only provides a lower bound for the Ricci curvature. Nevertheless, by means of viscosity PDE theory, we establish non-positivity of the Ricci tensor, and prove a structure theorem for such submanifolds. %complete maximal $p$-submanifolds in $\Hpq$.\\
\\
This problem is closely related to that of obtaining upper curvature bounds for the Blaschke metric of complete hyperbolic affine hyperspheres. Notably, by adapting our techniques to the affine setting, we recover classical results of Calabi and establish a new structure theorem in this context as well.

\subsection{Main results}
\subsubsection{Maximal submanifolds}
In the first part of the present paper, we consider the pseudo-hyperbolic space $\Hpq$, that is a pseudo-Riemannian space form of signature $(p,q)$ and of constant sectional curvature $-1$. A \emph{maximal submanifold} is a space-like submanifold -- that is one with a positive-definite first fundamental form -- whose mean curvature vanishes identically. The asymptotic Plateau problem concerning complete maximal $p$-submanifolds in $\Hpq$ has been extensively studied in the literature; see for instance \cite{bbz,abbz,BonsanteMaximalsurfacesuniversalTeichmullerspace,Colliergeometrymaximalrepresentationssurfacegroups$mathsfSO_02n$,LabouriePlateauproblemsmaximalsurfacespseudohyperbolicspace} and \cite{SeppiSmithToulisse} for the complete classification.
One of our first main results concerns the Ricci curvature of the induced metric.
\begin{theoremABC}\label{TheoremA}
Let $M$ be a complete maximal $p$-submanifold in $\Hpq$, where $p\ge 2$ and $q\ge 1$. Then the Ricci tensor of the induced metric is non-positive.
\end{theoremABC}
\begin{remark}\label{rem:possect}
	One could wonder whether the same bound holds for the sectional curvature, namely, whether maximal $p$-manifolds in $\Hpq$ are always Hadamard manifolds.	This is not the case: indeed, by combining the results contained in \cite{Tsujihomogeneousconvexconesnonpositivecurvature} and \cite{RungiEquiaffineimmersionspseudoRiemannianspaceformsa}, one can construct a complete maximal $p$-submanifold for which the maximum of the sectional curvature is strictly positive. Further details will be given in Remark \ref{rem:positivesectional}. Hence, this result is sharp with respect to the non-positivity of the tangent bundle of maximal $p$-manifolds in $\Hpq$.
\end{remark}

\subsubsection{Decomposition} Let $M_1,\dots, M_n$ be Riemannian manifolds. An isometric embedding of the product \(M=M_1\times\dots\times M_n\) into a pseudo-Riemannian manifold is called an \textit{extrinsic product} if the tangent spaces to its factors are mutually orthogonal with respect to the second fundamental form, namely, $\II|_{\Ta M_i\times\Ta M_j}$ identically vanishes whenever $i\ne j$. We refer to Section~\ref{sec:extrinsic in Hpq} for further details. Among extrinsic products, we call \textit{pseudo-flat} those for which each factor $M_i$ is either a spacelike geodesic or a point (see Definition~\ref{def:pseudoflat}).

\noindent We are now ready to state our structure result, which shows that degeneracy of the Ricci tensor at a single point imposes strong restrictions on the global geometry of the submanifold.
\begin{theoremABC}\label{TheoremB}Let $M$ be a complete maximal $p$-submanifold in $\Hpq$, where $p\ge 2$ and $q\ge 1$. Then $M$ is isometric to a Riemannian product $\mathbb E^k\times M_1$, where $k=\dim\ker(\operatorname{Ric}_M)$ and $M_1$ has negative-definite Ricci tensor. Moreover, each leaf $\mathbb E^k\times\{x\}$, for $x\in M_1$, is a $k$-dimensional pseudo-flat.
\end{theoremABC}

\noindent It is worth noting that, \textit{a priori}, the integer $k$ is not well defined, since the kernel of the Ricci tensor needs not have constant rank. The fact that its rank is indeed constant follows from Corollary~\ref{cor:KerRicParallel}.

\noindent Although the leaves of the Euclidean factor are shown to be \emph{pseudo-flats}, the Riemanian product decomposition $M=\mathbb E^k\times M_1$ provided by Theorem \ref{TheoremB} does not, in general, arise from an extrinsic product decomposition: we construct an explicit example of this fact in Section \ref{sec: intrinsic which is not extrinsic}.

\subsubsection{Hyperbolic affine hyperspheres}The proofs of the above results rely in part on techniques introduced by Calabi in the study of hyperbolic affine hyperspheres. These are affine hyper-surfaces in $\R^{n+1}$ endowed with a natural Riemannian metric, called the Blaschke metric, and a tensor encoding their extrinsic affine geometry, called the Pick tensor. Calabi proved in \cite[Theorem 5.1]{CalabiCompleteaffinehyperspheres} that the Ricci tensor of a complete Blaschke metric is non-positive. The fundamental results of Cheng--Yau \cite{ChengregularityMongeAmpereequationrmdetpartialsp2upartialxsbipartialsxsbjFxu,ChengCompleteaffinehypersurfacescompletenessaffinemetrics}, see also \cite{SasakiHyperbolicaffinehyperspheresa,GigenaconjectureCalabia,LiCalabiconjecturehyperbolicaffinehyperspheresa,LiCalabiconjecturehyperbolicaffinehyperspheresII}, establish a correspondence between complete hyperbolic affine hyperspheres (up to scaling), properly convex open cones in $\R^{n+1}$ and properly convex projective domains in $\R\mathbb{P}^n$. By refining Calabi's techniques and exploiting the similarities between the structure equations in the affine hyperspheres and in the maximal submanifold settings, we obtain a splitting result for hyperbolic affine hyperspheres as Calabi products (see the construction in \cite[\S 3]{CalabiCompleteaffinehyperspheres}).
\begin{theoremABC}\label{TheoremDnouveau}
	Let $M\subset\mathbb{R}^{n+1}$ be a complete hyperbolic affine hypersphere with Blaschke metric $h$ and let $k:=\dim(\ker\Ric_h)$. Then $M$ decomposes as the Calabi product of $k+1$ complete hyperbolic affine hyperspheres $(M_0,h_0),\ldots, (M_k,h_k)$, some of which may be points, with $\Ric_{h_0\oplus\ldots\oplus h_k}<0$.
\end{theoremABC}
\noindent Calabi products are also characterized in terms of cone splittings. Thus the last Theorem can be reformulated as follows.
\begin{theoremABC}\label{TheoremE}
Let $M\subset\R^{n+1}$ be a complete hyperbolic affine hypersphere with Blaschke metric $h$, let $\mathcal C\subset\R^{n+1}$ be its associated properly convex open cone and let $k:=\dim(\ker\Ric_h)$. Then $\mathcal C$ decomposes as a direct product of $k+1$
irreducible properly convex open cones.
\end{theoremABC}
\noindent Moreover, the above result yields the following characterisation of irreducible properly convex domains.
\begin{theoremABC}\label{TheoremC}
Let $M\subset\R^{n+1}$ be a complete hyperbolic affine hypersphere and let $\mathcal C\subset\R^{n+1}$ be its associated properly convex open cone. Then the following are equivalent:
\begin{itemize}
	\item The Ricci tensor of the Blaschke metric is negative definite;
	\item The cone $\mathcal C$ is irreducible;
	\item The properly convex domain $\Omega=\mathbb{P}(\mathcal C)$ is irreducible.
	\end{itemize}
\end{theoremABC}
\noindent The property of the convex domain (resp. the cone) being \emph{irreducible} means that it cannot be written as a projective join (resp. a direct product) of two other properly convex domains (resp. convex cones), as we shall explain in Section \ref{sec: irreducible cone}.
\begin{remark}
During the preparation of the manuscript, a particular case of Theorem~\ref{TheoremC} was obtained independently by Tamburelli (\cite[Theorem D]{TamburelliPositivitysimplicialvolumeconvexprojectivemanifolds}): more precisely, Tamburelli showed that Theorem~\ref{TheoremC} holds among the class of \textit{divisible} properly convex cones. Recall that a cone is called divisible if it is preserved by a discrete subgroup $\Gamma$ of $\SL_{n+1}(\R)$, and the projective action is co-compact. Equivalently, the corresponding affine hypersphere admits a co-compact action by isometries. In this sense,  Theorem~\ref{TheoremC} should be understood as the universal version of \cite[Theorem D]{TamburelliPositivitysimplicialvolumeconvexprojectivemanifolds}.
\end{remark}
%In this article, we study the Ricci curvature of complete maximal $p$-submanifolds of the pseudo-hyperbolic space $\Hpq$, where $p\ge 2$ and $q\ge 1$. Our main result shows that the Ricci tensor is non-positive, in every codimension. We also characterize the submanifolds for which the Ricci tensor has an isotropic direction: these are precisely the submanifolds that split intrinsically as a Riemannian product $M \times \R$. This characterization is strikingly different from an extrinsic product decomposition, arrising at the maximum locus of scalar curvature \cite{MorianiTrebeschi}. Indeed, we construct examples of such intrinsic products that do not arise as extrinsic products in $\Hpq$.
%A surprising feature of the proof is that it brings techniques from the theory of hyperbolic affine spheres into the study of maximal submanifolds in pseudo-hyperbolic space. This connection also provides a natural framework for understanding the rigidity and decomposition phenomena appearing in our results. Indeed, our techniques use ideas of Calabi \cite{CalabiCompleteaffinehyperspheres}, and provide a stronger result concerning hyperbolic affine spheres, namely that the Ricci tensor have an isotropic direction if and only if the affine sphere writes as a Calabi product of an affine sphere with a point.

\subsection{Ricci curvature for maximal submanifolds}\label{sec: intro Ricci curvature maximal submanifolds}
We start by focusing on complete space-like maximal $p$-submanifolds in $\Hpq$. Before discussing the techniques used in the proof of Theorem \ref{TheoremA}, we would like to recall the state of the art.
\\ \\
The surface case, that is when $p=2$, is well understood. In this case, Ricci curvature coincides with sectional curvature, which has been proved to be non-positive by \cite{ChengSpacelikesurfacesantideSitterspace} (see also \cite{BonsanteMaximalsurfacesuniversalTeichmullerspace,LabourieQuasicirclesquasiperiodicsurfacespseudohyperbolicspacesa}) in the general case. In higher dimension, the non-positivity of the scalar curvature of the induced metric was established in a recent work of the first and third authors \cite[Theorem A.1]{MorianiTrebeschi}. One of the key ideas in their work was to derive a non-trivial differential equality for the Laplacian of the squared norm of the second fundamental form, a quantity directly related to the scalar curvature $\operatorname{Scal}_M$ of the induced metric. They also proved Theorem~\ref{TheoremA} for $q=1$ (\cite[Theorem C]{MorianiTrebeschi}). However, their argument cannot be generalised in higher codimension.\\ \\
When addressing the Ricci curvature, the problem becomes substantially more delicate, since one has to determine the sign of a symmetric $(0,2)$-tensor pointwise, rather than simply control its trace. As already mentioned in the introduction, the main idea is to adapt to our setting techniques introduced by Calabi in the study of hyperbolic affine hyperspheres \cite{CalabiCompleteaffinehyperspheres}. More precisely, if $g_{\Ta}$ and $\II$ denote the induced metric and the second fundamental form of the maximal $p$-submanifold $M$, respectively, the Gauss equation gives $\operatorname{Ric}_M(X,Y)=-(p-1)g_{\Ta}(X,Y)+\langle \mathrm{II}(X,\cdot),\mathrm{II}(Y,\cdot)\rangle$. We then consider the continuous function $$\Phi_1(x):=\max_{v\in T_x^1M}\operatorname{Ric}_M(v,v)=-(p-1)+\max_{v\in T_x^1M}\|\mathrm{II}(v,\cdot)\|^2,$$ which is precisely the largest eigenvalue of the Ricci tensor at $x$. Thus, proving $\operatorname{Ric}_M\leq 0$ is equivalent to showing that $\Phi_1\leq 0$ everywhere. The main difficulty is that, although $\Phi_1$ is continuous, it need not be smooth. Nevertheless, we prove that $\Delta\Phi_1\geq 2p\Phi_1$ in the barrier sense, and hence in the viscosity sense (Lemma \ref{lem:Phi diff ineq}). We then use the fact that the norm of the second fundamental form is uniformly bounded by \cite{Ishihara}; see also \cite{MorianiTrebeschi} for the sharp upper bound. As a consequence, $\Phi_1$ is bounded from above. Combining this with the viscosity Omori--Yau maximum principle recalled in Section \ref{sec: viscosity solutions}, we obtain $\sup_M\Phi_1\leq 0$, and therefore $\operatorname{Ric}_M\leq 0$ as claimed in Theorem \ref{TheoremA}.

\begin{remark}\label{rem:positivesectional}
	As we shortly observed in Remark \ref{rem:possect}, the conclusion of Theorem~\ref{TheoremA} cannot, in general, be strengthened to non-positivity of the sectional curvature. Indeed, it the recent work \cite{RungiEquiaffineimmersionspseudoRiemannianspaceformsa}, the second author built an isometric maximal embedding of $M\times\R$ in $\hyp^{p+1,p}$, for any complete hyperbolic affine hyper-sphere $M$ of dimension $p$. Since Tsuji (\cite[Corollary 3.5]{Tsujihomogeneousconvexconesnonpositivecurvature}) constructed an explicit example of a $6$-dimensional complete hyperbolic affine hypersphere with strictly positive sectional curvature on a $2$-plane, the second author construction produces a complete $7$-dimensional maximal submanifold in $\H^{7,6}$ whose sectional curvature achieves positive values.
\end{remark}
\subsection{Decomposition and extrinsic products}\label{sec: intro decomposition maximal complete}
We next discuss Theorem \ref{TheoremB}, namely the splitting theorem for complete maximal $p$-submanifolds of $\Hpq$ (see Section \ref{sec: proof of Theorem B}). The idea is to use a refinement of the techniques described in Section \ref{sec: intro Ricci curvature maximal submanifolds}. More precisely, for each $k=1,\ldots,p$, we introduce continuous, but not necessarily smooth, functions $\Phi_k:M\to\mathbb{R}$ defined as follows. Given a point $x\in M$, the value of $\Phi_k$ at $x$ coincides with the sum of the $k$ largest eigenvalues of $\operatorname{Ric}_M(x)$. In particular, when $k=1$, we recover the function introduced in the previous section, namely the largest eigenvalue of the Ricci tensor, while for $k=p$ we obtain the sum of all its eigenvalues, that is, the scalar curvature. The idea is then to consider, pointwise, the vector space given by the kernel of the Ricci tensor. A priori, its dimension could vary from point to point along the submanifold, but we show that this never occurs since, whenever one of the functions $\Phi_k$ vanishes at a point, it must vanish identically (Corollary \ref{cor: Phi vanishes identically}). As a consequence of the construction and of direct computations, $\ker(\operatorname{Ric}_M)$ defines a parallel distribution (Corollary \ref{cor:KerRicParallel}). Since complete maximal $p$-submanifolds are simply connected, the de Rham decomposition theorem applies and yields an isometric splitting $M\cong L\times M_1$, where $L$ is tangent to $\ker(\operatorname{Ric}_M)$ and $M_1$ has negative-definite Ricci tensor. A direct computation, using a fundamental inequality already employed in the proof of Theorem~\ref{TheoremA}, shows that, for every $x\in M_1$, the submanifolds $L\times\{x\}$ are totally geodesic, have parallel second fundamental form, and have flat normal bundle. Applying the characterisation in Proposition~\ref{prop: kappa pseudo-flat}, we conclude that they are $k$-dimensional pseudo-flats; see Definition~\ref{def:pseudoflat}.
\\ \\
\noindent It is worth pointing out that our result shows a strong rigidity: the sole existence of an isotropic vector for the Ricci tensor at one point forces an intrinsic global splitting (see Corollary \ref{cor:KerRicParallel}). In contrast with the scalar curvature case, this splitting does not in general force the submanifold to be an extrinsic product (\cite[Theorem A]{MorianiTrebeschi}). Indeed, in Section \ref{sec: intrinsic which is not extrinsic}, for any $p\ge 2$ we construct a complete maximal $(p+1)$-submanifold of $\H^{p+1,p}$ for which the integral leaves of $\ker(\operatorname{Ric}_M)$ are one-dimensional, while the Ricci-negative factor is isometric to $p$-dimensional hyperbolic space. Such a construction appeared for the first time in \cite[\S 4.1]{RungiEquiaffineimmersionspseudoRiemannianspaceformsa}. Then a direct computation shows that the resulting submanifold cannot arise as an extrinsic product; see Section \ref{sec:extrinsic in Hpq} for the definition. This example shows that the phenomenon described above is, in a certain sense, sharp. Indeed, the first and third authors proved in \cite[Theorem C]{MorianiTrebeschi} that, when $q=1$, the existence of an isotropic vector for the Ricci tensor at a single point forces a complete maximal $p$-submanifold to be an extrinsic product.
\subsection{New results for hyperbolic affine hyperspheres}\label{sec: intro hyperbolic affine spheres}
As briefly mentioned in the first part of the introduction, some of the ideas used in the study of maximal submanifolds of pseudo-hyperbolic spaces originate from the theory of hyperbolic affine hyperspheres. The connection between these two settings has already been observed in the literature from different points of view (\cite{ViaggiGeometriccomponentsrepresentationspacesrobustfamiliessubmanifolds, RungiEquiaffineimmersionspseudoRiemannianspaceformsa}). These are special immersions into $\mathbb{R}^{n+1}$ studied within the more general framework of affine differential geometry; see \cite{NomizuSasaki} for further details. They come equipped with a Riemannian metric $h$, called the Blaschke metric, and a $(1,2)$-tensor $K$, called the Pick tensor, whose associated $(0,3)$-tensor is totally symmetric. A fundamental result of Calabi \cite[Theorem 5.1]{CalabiCompleteaffinehyperspheres} shows that, when $h$ is complete, its Ricci tensor $\operatorname{Ric}_h$ is non-positive. The proof relies on the special form of the affine Gauss--Codazzi equations, which are formally very similar to those satisfied by maximal submanifolds. For this reason, we are able to recover Calabi's result using the modern theory of viscosity PDEs together with the Omori--Yau maximum principle in this setting. Subsequently, by following essentially the same strategy as in Section \ref{sec: intro decomposition maximal complete}, we are able to prove an analogous intrinsic splitting theorem in this setting (Theorem \ref{thm: affine sphere splitting}).
\\ \\
The most interesting feature of the affine hypersphere setting is that one can say more than the existence of an isometric splitting. To explain this, we briefly recall that Calabi (\cite{CalabiCompleteaffinehyperspheres}) introduced a construction which, starting from two hyperbolic affine hyperspheres $f_i:M_i\to\mathbb{R}^{n_i+1}$, for $i=1,2$, produces explicitly a new hyperbolic affine hypersphere $f:M_1\times M_2\times\mathbb{R}\to\mathbb{R}^{n_1+n_2+2}$ (see Equation \eqref{eq: Calabi product definition}). Moreover, the Blaschke metric of $f$ is a product metric whose factors are given, up to constant rescaling, by the Blaschke metrics of the two affine hyperspheres together with the flat metric on $\mathbb{R}$. It is therefore immediate that a Calabi product always has at least one isotropic direction for the Ricci tensor. In Theorem \ref{TheoremDnouveau}, we prove that the converse also holds: if there exists an isotropic vector for the Ricci tensor at one point, then the hyperbolic affine hypersphere is affinely equivalent to a Calabi product. Our proof is based on an analysis of the Pick tensor together with previous results of Hu--Li--Vrancken (\cite{HuCharacterizationsCalabiproducthyperbolicaffinehyperspheres}).
\\ \\
The new results for hyperbolic affine hyperspheres are not limited to this interpretation of the isometric splitting in terms of the Calabi product, but also allow us to obtain further geometric consequences. As already mentioned, a fundamental result of Cheng--Yau (\cite{ChengregularityMongeAmpereequationrmdetpartialsp2upartialxsbipartialsxsbjFxu, ChengCompleteaffinehypersurfacescompletenessaffinemetrics}) establishes a correspondence between complete hyperbolic affine hyperspheres, properly convex cones, and properly convex domains in projective space. Moreover, combined with a result of Sasaki (\cite[Proposition 3]{SasakiHyperbolicaffinehyperspheresa}), this implies that a hyperbolic affine hypersphere is a Calabi product if and only if the cone $\mathcal C$ over the corresponding convex domain is \emph{reducible}, namely it splits as a product $\mathcal C=\mathcal C_1+\mathcal C_2$, where $\mathcal C_i\subset V_i$ are properly convex open cones and $\R^{n+1}=V_1\oplus V_2$. Combining our results with the discussion above, we obtain Theorem \ref{TheoremC} directly. In fact, we can say more: if $M$ splits isometrically as $\mathbb{R}^k\times M_1$, where $M_1$ has negative-definite Ricci tensor and $k=\dim\ker(\operatorname{Ric}_h)$, then the cone $\mathcal C$ associated with $M$ decomposes as a product of $k+1$ irreducible components (Theorem \ref{TheoremDnouveau}).

\subsection{Organization on the paper}
In Sections \ref{section:preliminaries}, we introduce the background about submanifolds in pseudo-Riemannian spaceforms. Section \ref{sec:decomposition} is devoted to examples: we define extrinsic product, and show the existence of maximal $p$-submanifolds with degenerate Ricci tensor which are not extrinsic product.

Section~\ref{section:mainresults} is the core of the article, it contains the proofs of Theorems \ref{TheoremA} and \ref{TheoremB}, and of Corollary \ref{CorollaryC}. Finally, in Section \ref{section:affinespheres}, we apply the machinery developed inSection~\ref{section:mainresults} to the setting of affine hyper-spheres, which leads to the proofs of Theorems \ref{TheoremDnouveau}, \ref{TheoremE} and \ref{TheoremC}.
\subsection*{Acknowledgements}
The authors thank Luciano Mari for helpful explanations concerning the use of the viscosity Omori--Yau maximum principle and Andrea Tamburelli for discussion about hyperbolic affine hyperspheres. The authors are grateful to Francesco Bonsante, Timothé Lemistre, Andrea Seppi and Jérémy Toulisse for related discussions. The authors were funded by the European Union (ERC, GENERATE, 101124349). Views and opinions expressed are however those of the author(s) only and do not necessarily reflect those of the European Union or the European Research Council Executive Agency. Neither the European Union nor the granting authority can be held responsible for them.  

\subsection*{GenAI declaration}
We used large a language model (LLM) to identify the references \cite{PetersenclassificationgradientRiccisolitons} and \cite{Tsujihomogeneousconvexconesnonpositivecurvature}. Moreover, the decomposition of $(0,3)$-tensors described in Appendix \ref{appendix A} was obtained after an LLM suggested an analogy with the torsion tensor of a connection. Finally, all other uses were limited to language improvement.

	%General computations:
	\section{Preliminaries}\label{section:preliminaries}
\noindent In this preliminary section, we recall several standard formulas associated with maximal submanifolds of \(\Hpq\). We adopt the following convention: if \(\nabla\) denotes a connection on a vector bundle \(E\), then its curvature tensor is defined by
\[R^\nabla_{X,Y}v:=\nabla_X\nabla_Yv-\nabla_Y\nabla_X v-\nabla_{[X,Y]}v\ ,\]
for every \(X,Y\in\Gamma(\Ta M)\) and \(v\in\Gamma(E)\).

\subsection{Differential geometry of space-like maximal submanifolds}\label{sec: setting and notations}

\subsubsection{Pseudo-hyperbolic space} Let $p$, $q$ be two integers with $p\geq 2$ and $q\geq 1$. Denote by $\R^{p,q+1}$ the real vector space $\R^{p+q+1}$ endowed with the bilinear symmetric form $g(\cdot,\cdot)$ satisfying $g(x,x)=x_1^2+\ldots+x_p^2-x_{p+1}^2-\ldots-x_{p+q+1}^2$. The pseudo-hyperbolic space with signature $(p,q)$, denoted by $\Hpq$, is defined as follows:
$$\Hpq:=\{x\in\R^{p,q+1} \mid g(x,x)=-1\}.$$
%\[\Hpq:=\{\mbox{negative definite lines in}\R^{p,q+1}\}\ .\]

\noindent The metric $g$ induces a signature $(p,q)$ constant curvature $-1$ metric, still denoted $g$, on $\Hpq$, that is also geodesically complete.

\subsubsection{Space-like submanifolds}
An immersed submanifold \(\sigma\colon M\to \Hpq\) is called \emph{space-like} if the restriction of the ambient pseudo-Riemannian metric $g$ to the tangent bundle  \(\Ta M\) is a Riemannian metric. If $M$ is a space-like submanifold of $\Hpq$, then the bundle ${\Ta\Hpq}_{|M}$ splits orthogonally as ${\Ta\Hpq}_{|M}=\Ta M\oplus\No M$, and the ambient metric $g$ accordingly splits as $g=g_\Ta\oplus g_\No$. Hereafter, we will assume the dimension of $M$ to be $p$: it follows that the restriction \(g_\No\) of the ambient pseudo-Riemannian metric to the normal bundle \(\No M\) is negative-definite. Throughout, we therefore endow \(\No M\) with the positive-definite metric \(-g_\No.\) We denote by \(\II_M\in\Gamma(\operatorname{Sym}^2(\Ta^*M)\otimes \No M)\)
the second fundamental form of the immersion. A space-like submanifold $M$ is said to be \emph{maximal} if  \(\operatorname{tr}_{g_\Ta}(\II_M)=0\). The connections and Riemann curvature tensor of $\Hpq$ are denoted by $\nb$ and $\Rb$, respectively. We denote by \(\nt\) and $\Rt$ the induced connection on $\Ta M$ and its associated curvature tensor, respectively, and by \(\nn\) and $\Rn$ the normal connection on $\No M$ and its associated curvature tensor, respectively. Any other induced connection on a vector bundle constructed from \((\Ta M,\nt)\) and \((\No M,\nn)\) will simply be denoted by \(\nabla\), whenever no ambiguity can arise from the context.
\begin{remark}\label{rem: complete and bound II}
We point out that throughout this work we shall always assume that the positive-definite metric induced on \(\Ta M\) is \emph{complete}. By the work of Seppi--Smith--Toulisse \cite[Theorem A]{SeppiSmithToulisse}, such submanifolds exist in abundance and they are all diffeomorphic to \(\mathbb R^p\). In the Lorentzian case, that is for $q=1$, the third author showed that all maximal hyper-surfaces are complete (\cite[Theorem B]{TrebeschiConstantmeancurvaturehypersurfacesantideSitterspacea}).
\end{remark}
\subsubsection{The fundamental equations}
The following theorem is standard and can be found, for instance, in \cite[Chapter 1 - \S 1.3]{DajczerSubmanifoldtheory}.
\begin{theorem}\label{thm:fundamentalequation}
	Let \(\sigma\colon M\to \Hpq\) be a maximal immersion with second fundamental form $\II$. Then, for every vector fields $X$, $Y$, $Z$, $W$ in \(\Gamma(\Ta M)\) and \(\xi\) in \(\Gamma(\No M)\), the following equations hold:
	\begin{align}
		\Rt_{X,Y}Z&=-\bigl[\gt{Y}{Z}X-\gt{X}{Z}Y\bigr]+B_{\II(Y,Z)}X-B_{\II(X,Z)}Y\ ,\tag{Gauss}\label{eqGauss}
		\\[0.5em]
		(\nabla_X\II)(Y,Z)&=	(\nabla_Y\II)(X,Z)\ ,\tag{Codazzi}\label{eqCodazzi}
		\\[0.5em]
		\Rn_{X,Y}\xi	&=	\II\bigl(B_\xi(Y),X\bigr)-\II\bigl(B_\xi(X),Y\bigr)\ ,
		\tag{Ricci}\label{eqRicci}
	\end{align}
	where, for every \(\xi\in\Gamma(\No M)\), the endomorphism
	\(B_\xi\in\Gamma(\operatorname{End}(\Ta M))\) is defined by
	\[
	\gt{B_\xi X}{Y}=\gn{\vphantom{B_\xi}\II(X,Y)}{\xi}\ .
	\]
\end{theorem}

\subsubsection{Ricci curvature}\label{subsec: Ricci curvatura maximal submanifolds}
Since throughout this article we are mainly interested in the Ricci curvature of maximal \(p\)-submanifolds, we briefly recall how to derive an expression that will be useful for our purposes. With our conventions, the Ricci tensor is defined by taking the trace of the Riemann curvature tensor:
\begin{equation}\label{eq: Ricci first definition}
\operatorname{Ric}_M(X,Y):=\operatorname{tr}\bigl(Z\longmapsto \Rt_{Z,X}Y\bigr)=\sum_{i=1}^p\gt{\Rt_{e_i,X}Y}{e_i}\ , 
\end{equation}
where \((e_1,\dots e_p)\) is a local \(g_\Ta\)-orthonormal basis. By using the \ref{eqGauss} Equation in Equation \eqref{eq: Ricci first definition}, we obtain
\[
\Ric_M(X,Y)=-(p-1)\gt{X}{Y}+\gn{\II(X,Y)}{H} + \sum_{i=1}^p -\gn{\II(X,e_i)}{\II(Y,e_i)}\ .
\]
By maximality of \(M\), the mean curvature $H$ vanishes. Thus,
\begin{equation*}
\Ric_M(X,Y)=-(p-1)\gt{X}{Y} + \sum_{i=1}^p -\gn{\II(X,e_i)}{\II(Y,e_i)}\ .
\end{equation*}
\begin{remark}
	Since $g_\No$ is negative definite,
	\begin{equation}\label{eq:Riclowerbound}
		\Ric_M(X,X)=-(p-1)\gt{X}{X} + \sum_{i=1}^p -\gn{\II(X,e_i)}{\II(X,e_i)}\ge-(p-1)\gt{X}{X}\ ,
	\end{equation}
	with equality if and only if $\II(X,\cdot)=0$. It follows that the global minimizers for Ricci curvature among complete maximal $p$-submanifolds are precisely the totally geodesic submanifolds.
\end{remark}

%	contenuto...
%The Ricci curvature is obtained by tracing the Riemann curvarture tensor. Using \ref{eqGauss}, we obtain for a unit tangent vector $X$ to $M$ the following:\et{better recall that it works due to $\trace(T)=0$}
%\[\Ric(X,X) = -(p-1) + \|\II(X,\cdot)\|^2_{\Ta^*M\otimes\E}\ .\]
%{\color{purple}\[\Ric(X,Y)= -(p-1)g(X,Y) + \scal{\II(X,\cdot)}{\II(Y,\cdot)}_{\Ta^*M\otimes\E}\ \]}

\subsection{Differential operators on vector bundles }
In this section we introduce two different differential operators: the Hodge Laplacian and the Rough Laplacian, both defined on smooth sections of some vector bundles. They will be fundamental in proving the Bochner-type formula involving the second fundamental form and the Ricci tensor.
\subsubsection{The Hodge Laplacian and harmonic \(1\)-forms}\label{subsec: Hodge Laplacian}

Let $\left(\V,\scal{\cdot}{\cdot}\right)$ be a Riemannian vector bundle endowed with a metric connection, over $\left(M,g_\Ta\right)$. The connection on $\V$, together with the Levi-Civita connection of $g_\Ta$ provide connections on the tensor products of $\V$, $\Ta M$ and their duals, denoted hereafter by $\nabla$.

\begin{definition}\label{def: Hodge Laplacian}
	The \emph{Hodge Laplacian} is defined by
	\begin{align*}
		\Delta_0: \Omega^1&(M,\V)  \longrightarrow \Omega^1(M,\V)\\
		\alpha & \longmapsto \Delta_0 \alpha := d_\nabla {d_\nabla}^*\alpha +{d_\nabla}^*d_\nabla \alpha\ ,
	\end{align*}
	where $d_\nabla$ denotes the exterior covariant derivatives associated with the connections $\nabla$ and ${d_\nabla}^*$ denote their formal adjoints with respect to the natural pairings on $\bigoplus_k\Omega^k(M,\V)$.
\end{definition}

\begin{definition}
	A section $\alpha$ of $\Omega^1(M,\V)$ is said to be a \emph{harmonic 1-form} whenever $\Delta_0 \alpha = 0$.
\end{definition}
\noindent The second fundamental form \(\II\) of a maximal space-like $p$-submanifold of \(\Hpq\) may be regarded as a \(1\)-form with values in the bundle
\(\Ta^*M\otimes\No M.\) This bundle is naturally endowed with the Riemannian metric \(g_\Ta^{-1}\otimes(-g_\No)\) and the metric connection $\left(\nt\right)^*\otimes\nn$.
\begin{proposition}[{\cite[Corollary 5.3]{MorianiTrebeschi}}]\label{prop: II harmonic 1 form}
The second fundamental form \(\II\) of a maximal space-like \(p\)-submanifold in \(\Hpq\) is a harmonic \(1\)-form.
\end{proposition}

\subsubsection{Rough Laplacian of the second fundamental form}
In this subsection, we study a Laplacian different from the Hodge Laplacian introduced in Definition \ref{def: Hodge Laplacian}. This operator will allow us to derive a fundamental identity when applied to the second fundamental form of the maximal submanifold. Working again in the setting of Subsection \ref{subsec: Hodge Laplacian}, the Levi--Civita connection of \((M,g_\Ta)\) and the metric connection on \((\V,\scal{\cdot}{\cdot})\) induce a connection \(\nabla\) on \(\V\)-valued \(1\)-forms. 
\begin{definition}
The \emph{rough Laplacian} of a \(\V\)-valued \(1\)-form \(\alpha\) is defined by
\[
\Delta\alpha:=\trace_{g_\Ta}\bigl(\nabla^2\alpha\bigr)\in\Omega^1(M,\V)\ .
\]
\end{definition}
\noindent It is worth clarifying the notation used in the preceding definition. The tensor \(\nabla^2\alpha\) is a smooth section of the bundle
\[
\Ta^*M\otimes\Ta^*M\otimes\Ta^*M\otimes\V\ ,
\]
and its trace is taken with respect to the first two entries. More precisely, if \((e_1,\ldots,e_p)\) is a local \(g_\Ta\)-orthonormal frame, then
\[\Delta\alpha=\sum_{i=1}^p\left(\nabla_{e_i}\nabla_{e_i}\alpha-\nabla_{\nt_{e_i}e_i}\alpha
\right)\ .
\]
Equivalently, for every \(X\in\Gamma(\Ta M)\),
\[
(\Delta\alpha)(X)=\sum_{i=1}^p\left(\nabla^2\alpha\right)(e_i,e_i,X)\ .
\]

\begin{proposition}\label{prop: rough Laplacian for II tensorial}
	Let \(M\) be a space-like maximal \(p\)-submanifold in \(\Hpq\) and denote by \(\II\) its second fundamental form. For any two vector fields $X$ and $Y$ on $M$, the following identity holds:
	\begin{align*}
	\trace_{g_\Ta}\big(\nabla^2\II\big)(X,Y) = & \trace_{g_\Ta}\left[ (Z,Z')\mapsto \II(B_{\II(Z',Y)}X,Z) - \II(B_{\II(Z',Y)}Z,X) \right. \\
		& \left.  - \II(B_{\II(X,Z')}Z,Y) + \II(B_{\II(Z,Y)}X,Z') - \II(B_{\II(X,Y)}Z,Z')\right]\\
		& -p\II(X,Y)\ . %\textcolor{red}{-\II(X,Y)}   \textcolor{green}{-\phi\phi^\dagger \II(X,Y)} 
	\end{align*}
	%where the red term arrises in the case where $(\E,h)=(\Ta M,g)$ (affine spheres), and disapears if $\E$ is orthogonal to $\Ta M$ (maximal surfaces). The green term is the new presentation of the various cases, with the use of $\phi$.
\end{proposition}
\begin{proof}
	Throughout the proof, we shall denote by $(e_i)_{i=1}^p$ a local \(g_\Ta\)-orthonormal frame of $(\Ta M,g_\Ta)$. We use this frame when computing traces or norms of tensors. By the Weitzenböck decomposition, \cite[Proposition 4.1]{MorianiTrebeschi}, seeing $\II$ as a $1$-form with values in $\Ta^*M\otimes\No M$,
	\[\trace_{g_\Ta}(\nabla^2\II)(X) = -\Delta_0\II+ \trace_{g_\Ta}\left[(Z,Z')\mapsto (R_{Z,X}\II)(Z')\right]\ ,\]
	where $R$ denotes the curvature tensor of the bundle $\Ta^*M\otimes\Ta^* M\otimes\No M$ endowed with the connection $\nabla$ induced by the Levi-Civita connection $\nt$ of $g_\Ta$ and the connection $\nn$. Since $\II$ is a harmonic 1-form (Proposition \ref{prop: II harmonic 1 form}), $\Delta_0\II=0$. Hence,
	\[
		\trace_{g_\Ta}(\nabla^2 \II)(X,Y) = \trace_{g_\Ta}\left[(Z,Z')\mapsto (R_{Z,X}\II)(Z',Y)\right]\  .
	\]
	Now, for every vector fields $Z$ and $Z'$ on $M$, we have
	\[
		(R_{Z,X}\II)(Z',Y) = \Rn_{Z,X}(\II(Z',Y)) - \II\left(\Rt_{Z,X}Z',Y\right) - \II\left(Z',\Rt_{Z,X}Y\right)\ .
	\]
	We take the trace of each part separately.
	
	\textbf{Part 1.} Using \ref{eqRicci} Equation, we have
	\[
		\Rn_{Z,X}(\II(Z',Y)) =% -[\scal{X}{\II(Z',Y)}Z - \scal{Z}{\II(Z',Y)}X]
		 \II(B_{\II(Z',Y)}X,Z) - \II(B_{\II(Z',Y)}Z,X)\ ,
	\]
%	\textcolor{green}{
%	\[
%		R^h_{Z,X}(\II(Z',Y)) = -[h(\phi X,\II(Z',Y))\phi Z - h (\phi Z,\II(Z',Y))\phi X] + \II(B_{\II(Z',Y)}X,Z) - \II(B_{\II(Z',Y)}Z,X)\ ,
%	\]
%	hence taking the trace we obtain
%	\begin{align*}
%		\sum_i -h(\phi X,\II(e_i,Y))\phi e_i +& h(\phi e_i,\II(e_i,Y))\phi X  \\
%		& + \trace_g\left[(Z,Z')\mapsto \II(B_{\II(Z',Y)}X,Z) - \II(B_{\II(Z',Y)}Z,X)\right]\ .
%	\end{align*}
%	For the first line, by symmetry of $h(\phi\cdot,\II(\cdot,\cdot))$, we obtain
%	\[
%		\sum_i -h(\phi e_i,\II(X,Y))\phi e_i + h(\phi Y, \II(e_i,e_i))\phi X\ ,
%	\]
%	that equals
%	\[
%		-\phi\phi^\dagger \II(X,Y)
%	\]
%	by tracelessness of $T$. Remark : $\phi\phi^\dagger$ gives us exactly the "quantity" of $\Ta M$ we recover in $\E$. $\phi\phi^\dagger T$ can be thought of as being "$T$ projected to the image of $\phi$".
%	}
	hence taking the trace we obtain
	\begin{align}
		%\sum_{i=1}^p \big(-\scal{X}{\II(e_i,Y)}e_i +& \scal{e_i}{\II(e_i,Y)}X\big)  \label{line1Ricci}\\&
		 \trace_{g_\Ta}\left[(Z,Z')\mapsto \II(B_{\II(Z',Y)}X,Z) - \II(B_{\II(Z',Y)}Z,X)\right]\ .\label{line2Ricci}
	\end{align}
	%For the first line, two cases are to be considered.\\$\bullet$ If $(\E,h)=(\Ta M,g)$, and if $T$ is totally symmetric, then Line \eqref{line1Ricci} is equal to	\[ -\II(X,Y)\ .\]	Indeed, $T$ is traceless, hence the second term vanishes.\\$\bullet$ If $(\E,h)$ is orthogonal to $(M,g)$, In particular, the first line vanishes since \(\No M\) is orthogonal to \(\Ta M\).
	
	\textbf{Part 2.} Using \ref{eqGauss} Equation, we have
	\[
		-\Rt_{Z,X}Z' = \gt{X}{Z'}Z - \gt{Z}{Z'}X - B_{\II(X,Z')}Z + B_{\II(Z,Z')}X\ .
	\]
	Taking the trace, and using the fact that $\II$ is traceless, we obtain
	\begin{equation}\label{line1Gauss}
		\sum_{i=1}^p \gt{X}{e_i}\II(e_i,Y)-p\II(X,Y) - \trace_{g_\Ta}\left[(Z,Z')\mapsto \II(B_{\II(X,Z')}Z , Y)\right]\ .
	\end{equation}
	
	\textbf{Part 3.} Using \ref{eqGauss} Equation, we have
	\[
	-\Rt_{Z,X}Y = \gt{X}{Y}Z - \gt{Z}{Y}X - B_{\II(X,Y)}Z + B_{\II(Z,Y)}X\ .
	\]
	Taking the trace, and using the fact that $\II$ is traceless, we obtain
	\begin{equation}\label{line2Gauss}
		-\sum_{i=1}^p \gt{e_i}{Y}\II(e_i,X) + \trace_{g_\Ta}\left[(Z,Z')\mapsto \II(B_{\II(Z,Y)}X , Z') - \II(B_{\II(X,Y)}Z , Z')\right]\ .
	\end{equation}
	We observe that the first terms in Equations \eqref{line1Gauss} and \eqref{line2Gauss} cancel when the two identities are added. Indeed, since \(\{e_1,\ldots,e_p\}\) is a local \(g_\Ta\)-orthonormal frame and \(\II\) is symmetric, we have
	\[
	\sum_{i=1}^p \gt{X}{e_i}\II(e_i,Y)=\II(X,Y)\ ,
	\]
	whereas
	\[-\sum_{i=1}^p \gt{e_i}{Y}\II(e_i,X)=	-\II(Y,X)=-\II(X,Y)\ .
	\]
	Finally, summing Equations \eqref{line2Ricci}, \eqref{line1Gauss} and \eqref{line2Gauss}, we obtain the desired result.
\end{proof}
\noindent Using local orthonormal frames \((e_i)_{i=1}^p\) and \((u_\alpha)_{\alpha=1}^q\) of \(\Ta M\) and \(\No M\), respectively, we write the second fundamental form in index notation as
\[
\II_{ij}^{\alpha}:=-\gn{\II(e_i,e_j)}{u_\alpha}\ .
\] The following result gives the local expression in index notation of Proposition \ref{prop: rough Laplacian for II tensorial}. The formula appearing below can also be found in \cite[Equation 3.3]{Ishihara}, although no proof is provided there.
\begin{corollary}\label{cor: Laplacian of II in indices}
	\begin{align*}
		\Delta\II_{ij}^\alpha & = -p \II_{ij}^\alpha %\textcolor{red}{-{\II_{ij}}^\alpha} \textcolor{green}{-{(\phi\phi^\dagger T)_{ij}}^\alpha}\\
		+ \sum_{k,l,\beta} \big(-2 \II_{kj}^\beta \II_{il}^\beta \II_{lk}^\alpha +  \II_{ij}^\beta \II_{kl}^\beta \II_{lk}^\alpha\big) \\ & \quad +\sum_{k,l,\beta}\big(  \II_{ik}^\beta \II_{kl}^\beta \II_{lj}^\alpha + \II_{kj}^\beta \II_{kl}^\beta \II_{li}^\alpha\big) \ .
	\end{align*}
\end{corollary}
\begin{proof}
	The formula follows from Proposition \ref{prop: rough Laplacian for II tensorial} and a direct computation of
	\[g_\No\big(\Delta\II(e_i,e_j),u_\alpha\big)\ ,\]
	using the fact that
	\[B_{u_\beta}e_m = -\sum_{l=1}^{p}\II_{ml}^\beta e_l\ .\qedhere \]
\end{proof}

	\section{Isometric decomposition for maximal submanifolds}\label{sec:decomposition}
This section has three main goals: first, we introduce the family of \textit{extrinsic products}. This explicit construction allows us to show the abundance of maximal $p$-submanifolds whose Ricci-tensor has kernel of arbitrary dimension.

Then, we study the subfamily of \textit{extrinsic products of totally geodesic spaces}. In dimension $p$, they have been characterised in \cite[Proposition 3.11]{MorianiTrebeschi}: we generalise the result to the lower dimensional case, which is crucial to us in order to study the decomposition announced in Theorem~\ref{TheoremB}.

Finally, we give an example of a maximal $p$-submanifold whose Ricci tensor has non-trivial kernel and which is not an extrinsic product, showing the sharpness of our characterisation (Theorem~\ref{TheoremB}).

\subsubsection{Notations in pseudo-euclidean and pseudo-hyperbolic spaces}

The flat connection of $\R^{p,q+1}$ is denoted by $D$. It induces the Levi-Civita connection $\nb$ of $\Hpq$. The usual Gauss equation for the induced connection implies that for every vector fields $X$ and $Y$ on $\Hpq$:
\[D_XY=\nb_XY+\II^{\Hpq}(X,Y)\ .\]
Since $\Hpq$ is the quadric of norm $-1$ vectors, we have $\II^{\Hpq}(X,Y)_x=g(X,Y)x$ for $x\in\Hpq$.

\subsection{Extrinsic product in $\Hpq$}\label{sec:extrinsic in Hpq}
Let $M=M_1\times\dots\times M_n$ be a product of smooth manifolds. An immersion \(\iota\colon M\hookrightarrow\R^{p,q+1}\) is called an \textit{extrinsic product} if there exists an orthogonal decomposition $\R^{p,q+1}=\R^{p_1,q_1+1}\oplus\dots\oplus\R^{p_n,q_n+1}$ and immersions \(\iota_i\colon M_i\hookrightarrow\R^{p_i,q_i+1}\) such that $\iota=\left(\iota_1,\dots,\iota_n\right)$.

We say that an immersion \(\iota\colon M\hookrightarrow\hyp^{p,q}\) is an extrinsic product if it is an extrinsic product in $\R^{p,q+1}$ whose image is contained in $\hyp^{p,q}$. We refer the interested reader to \cite[Section 8]{DajczerSubmanifoldtheory}, where the Riemannian and Lorentzian settings are carefully studied.

\begin{lemma}\label{lem:adaptedII}
	Let \(\iota:M=M_1\times\dots\times M_n\to\Hpq\) be an extrinsic product. Then its second fundamental form is adapted, namely $\II|_{\Ta M_i\times \Ta M_j}=0$ for all $i\ne j$.
\end{lemma}
\begin{proof}
	Let $\R^{p,q+1}=\R^{p_1,q_1+1}\oplus\dots\oplus\R^{p_n,q_n+1}$ be an orthogonal decomposition. If $i\ne j$, then $D_v \dot{\gamma}= 0$ for any tangent vector $v\in\Ta\R^{p_i,q_i+1}$ and any curve $\gamma\colon(a,b)\to\R^{p_j,q_j+1}$. It follows that the second fundamental form of an extrinsic product is adapted.
\end{proof}

\subsubsection{Constructing explicit products}
Let $\iota_i\colon(M_i,g_i)\hookrightarrow\hyp^{p_i,q_i}$ be a space-like isometric embedding with $1\le\dim M_i\le p_i$. Define $p:=p_1+\dots+p_n$ and $q:=n-1+q_1+\dots+q_n$; for any $\alpha=(\alpha_1,\dots,\alpha_n)\in\sph^{n-1}$, define the map
\begin{equation}\label{eq:extrinsicdef}
	\begin{tikzcd}[row sep=1ex]
		\iota_\alpha\colon M:=M_1\times\dots\times M_n\arrow[r,hookrightarrow] & \R^{p_1,q_1+1}\oplus\dots\oplus\R^{p_n,q_n+1}=\R^{p,q+1}\\
		(x_1,\dots x_n)\arrow[r,mapsto] & \alpha_1\iota_1(x_1)+\dots+\alpha_n\iota_n(x_n)\ .
	\end{tikzcd}
\end{equation}
\begin{lemma}
	Let $\alpha\in\sph^{n-1}$ such that $\alpha_i\ne0$, for all $i=1,\dots, n$ and denote by $g_\alpha$ the metric $g_\alpha:=\alpha_1^2g_1\oplus\dots\oplus\alpha_n^2 g_n$. Then the map \(\iota_\alpha\colon\left(M,g_\alpha\right)\to\hyp^{p,q}\) defined as in \eqref{eq:extrinsicdef} is an isometric embedding.
\end{lemma}
\begin{proof}
	The map $\iota_\alpha$ is an embedding of $M$ in $\R^{p,q+1}$ since for each $i=1,\dots,n$ the map $\iota_i$ is an embedding and $\alpha_i\ne0$. By assumption \(g(\iota_i(x_i),\iota_j(x_j))=-\delta_{ij}\) and $\alpha\in\sph^{n-1}$: it follows that \(g(\iota_\alpha(x),\iota_\alpha(x))=-1\), namely $\iota_\alpha$ takes value in $\hyp^{p,q}$.
	
	We now show that $\iota_\alpha$ is an isometry. Let $v=(v_1,\dots,v_n)$ and $w=(w_1,\dots,w_n)$ be two tangent vectors in $\Ta_x M$. Since each $\iota_i$ is an isometric embedding, we get
	\begin{align*}
		g(d\iota_\alpha(v),d\iota_\alpha(w))&=g\left(\sum_{i=1}^n\alpha_id\iota_i(v_i),\sum_{j=1}^n\alpha_jd\iota_j(w_j)\right)=\sum_{i,j=1}^n\alpha_i\alpha_jg(d\iota_i(v_i),d\iota_j(w_j))\\
		&=\sum_{i=1}^n\alpha_i^2g(d\iota_i(v_i),d\iota_i(w_i))=\sum_{i=1}^n\alpha_i^2g_i\left(v_i,w_i\right)\ ,
	\end{align*}
	concluding the proof.
\end{proof}

\begin{corollary}\label{cor:complete}
	An extrinsic product $M=(M_1,\ldots,M_n)$ is complete if and only if $M_i$ is complete for all $i=1,\dots n$.\qed
\end{corollary}

\subsubsection{Extrinsic curvature} We study the mean curvature of an extrinsic product, as a function of the mean curvatures of the factors. To begin, we start by recalling a fundamental fact about the second fundamental form.
\begin{lemma}\label{lem:sff}
	Let $c$ be a curve in $\hyp^{p,q}$. Then $\nb_{\dot{c}}\dot{c}=\ddot{c}-g(\dot{c},\dot{c})c$\ .
\end{lemma}
\begin{proof}
	Recall that $\No_{c(t)}\hyp^{p,q}$ is generated by $c(t)$, that is $g(\dot{c},c)=0$, hence
	\begin{align*}
		0=g(\ddot{c},c)+g(\dot{c},\dot{c})\ .
	\end{align*}
	It follows that
	\[\sff_x^{\Hpq}(\dot{c},\dot{c})=\frac{g(\ddot{c},c)}{g(c,c)}c=-g(\ddot{c},c)c=g(\dot{c},\dot{c})c\ ,\]
	which concludes the proof since by definition
	\[\nb_{v}w=D_{v}w-\sff^{\Hpq}(v,w)\ .\qedhere\]
\end{proof}

\begin{lemma}\label{lem:joinmeancurvature}
	Let $M$ be an extrinsic product. Denote by $H^M_{\iota_\alpha(x)}$ the mean curvature of $\iota_\alpha(M)$ at $\iota_\alpha(x_1,\dots,x_n)$, and by $H^{M_i}_{\iota_i(x_i)}$ the mean curvature of $\iota_i(M_i)$ at $\iota_i(x_i)$, with $\dim M_i=p_i$ for any $i=1,\dots,n$. Then
	\[H^M_{\iota_\alpha(x)}=\sum_{i=1}^n \frac{1}{\alpha_i}H^{M_i}_{\iota_i(x_i)}+\left(\frac{p_i}{\alpha_i}-p\alpha_i\right)\iota_i(x_i)\ .\]
\end{lemma}
\begin{proof}
	If $\gamma$ is a geodesic parametrized by arc length in $\iota_i(M_i)$, then $\sff^{M_i}(\dot{\gamma},\dot{\gamma})=\nb_{\dot{\gamma}}\dot{\gamma}$. By Lemma~\ref{lem:sff}, we get
	\begin{equation}\label{eq:nabgamma}
		\sff^{M_i}(\dot{\gamma},\dot{\gamma})=\ddot{\gamma}-\gamma\ .
	\end{equation}
	Let $(v_k^i)_{k=1}^{p_i}$ be an orthonormal basis of $\Ta_{\iota_i(x_i)}\iota_i\left(M_i\right)$, and denote by $\gamma^i_k(t):=\exp_{\iota_i(x_i)}(tv^i_k)$. By \eqref{eq:nabgamma}, we get
	\begin{equation}\label{eq:meancurvatureMi}
		H^{M_i}_{x_i}=\sum_{k=1}^{p_i}\sff^{M_i}(\dot{\gamma}^i_k,\dot{\gamma}^i_k)=\sum_{k=1}^{p_i}\left(\ddot{\gamma}^i_k-\gamma^i_k\right)=\sum_{k=1}^{p_i}\ddot{\gamma}^i_k-p_i \iota_i(x_i)\ .
	\end{equation}
	
	For any $x_j\in M_j$,
	\[c(t):=\iota_\alpha\left(\iota_1(x_1),\dots,\iota_{i-1}(x_{i-1}),\gamma\left(\frac{t}{\alpha_i}\right),\iota_{i+1}(x_{i+1}),\dots,\iota_{n}(x_n)\right)\]
	is a geodesic parametrized by arc length in $\iota_\alpha(M)$, since $\dot{c}=\left(\iota_\alpha\right)_*\dot{\gamma}$. By using that $\ddot{c}=\frac{1}{\alpha_i}\ddot{\gamma}$ together with Lemma~\ref{lem:sff}, we obtain
	\[
	\sff^M(\dot{c},\dot{c})=\ddot{c}-c=\frac{1}{\alpha_i}\ddot{\gamma}-c\ .
	\]
Let us define the geodesic $c^i_k$ using $\gamma^i_k$ as above. By Lemma~\ref{lem:sff} and \eqref{eq:meancurvatureMi},
	\[
	\sum_{k=1}^{p_i}\sff^{M}(\dot{c}^i_k,\dot{c}^i_k)=\sum_{k=1}^{p_i}\left(\frac{1}{\alpha_i}\ddot{\gamma}^i_k-c_k^i\right)=\frac{1}{\alpha_i}\left(H^{M_i}_{\iota_i(x_i)}+p_i\iota_i(x_i)\right)-p_i\sum_{j=1}^n\alpha_j\iota_j(x_j)\ .
	\]
	Summing over $i=1,\dots,n$, we obtain
	\begin{align*}
		H^M_{\iota_\alpha(x)}&=\sum_{i=1}^n\sum_{k=1}^{p_i}\sff^{M}(\dot{c}_k^i,\dot{c}^i_k)=\sum_{i=1}^n\frac{1}{\alpha_i}\left(H^{M_i}_{\iota_i(x_i)}+p_i\iota_i(x_i)\right)-\sum_{i=1}^np_i\sum_{j=1}^n\alpha_j \iota_j(x_j)\\
		&=\sum_{i=1}^n\frac{1}{\alpha_i}H^{M_i}_{\iota_i(x_i)}+\sum_{i=1}^n \left(\frac{p_i}{\alpha_i}-p\alpha_i\right)\iota_i(x_i)\ ,
	\end{align*}
	concluding the proof.
\end{proof}

\begin{proposition}\label{pro:maxjoin}
	Let $(M_i,g_i)$ be a Riemannian $p_i$-manifold, $\iota_i\colon(M_i,g_i)\hookrightarrow\hyp^{p_i,q_i}$ be an isometric embedding, and $\alpha\in\sph^{n-1}$ such that $\alpha_i\ne0$, for $i=1,\dots,n$. Then, $\iota_\alpha\colon M\hookrightarrow\hyp^{p,q}$ is a maximal $p$-submanifold in $\hyp^{p,q}$ if and only if $\iota_i(M_i)$ is a maximal $p_i$-submanifold in $\hyp^{p_i,q_i}$ and $\alpha_i^2=p_i/p$, for all $i=1,\dots,n$.
\end{proposition}
\begin{proof}
	By Lemma~\ref{lem:joinmeancurvature}, the mean curvature of $\iota_\alpha(M)$ at $\iota_\alpha(x_1,\dots,x_n)$ is 
	\[H^M_{\iota_\alpha(x)}=\sum_{i=1}^n \frac{1}{\alpha_i}H^{M_i}_{\iota_i(x_i)}+\left(\frac{p_i}{\alpha_i}-p\alpha_i\right)\iota_i(x_i)\ .\]
	Since $\Ta_{\iota_i(x_i)}\hyp^{p_i,q_i}$ coincides with the orthogonal complement of $\iota_i(x_i)$ inside $\R^{p_i,q_i+1}$, we have the following orthogonal decomposition:
	\[
	\R^{p,q+1}=\bigoplus_{i=1}^n\R^{p_i,q_i+1}=\bigoplus_{i=1}^n\left(\mathrm{Span}\left(\iota_i(x_i)\right)\oplus \Ta_{\iota_i(x_i)}\hyp^{p_i,q_i}\right)\ .
	\]
	It follows that $H^M$ identically vanishes if and only if $\alpha_i^2=p_i/p$, and $H^{M_i}$ identically vanishes, \textit{i.e.} each $M_i$ is a maximal $p_i-$submanifold in $\hyp^{p_i,q_i}$, for each $i=1,\dots,n$, concluding the proof.
\end{proof}
\begin{remark}
	The same proof works if $d_i:=\dim(M_i)<p_i$ for some $i$. In that case, $\alpha_i^2$ must be equal to $d_i/\sum_{j=1}^nd_j$.
\end{remark}

\subsection{Extrinsic products of totally geodesic spaces} A special class of extrinsic products is the case when all $M_i$'s are totally geodesic space-like $p_i$-submanifolds, hence copies of $\hyp^{p_i}$. These submanifolds have been widely studied under different names: a non-exhaustive list is \cite{Ishihara,BarbotDeformationsFuchsianAdSrepresentationsarequasiFuchsian,BonsanteMaximalsurfacesuniversalTeichmullerspace,BeyrerKassel,TrebeschiConstantmeancurvaturehypersurfacesantideSitterspacea}.

\begin{definition}\label{def:pseudoflat}
	A \emph{pseudo-flat} is an extrinsic product in $\Hpq$ whose factors $M_i$ are either space-like geodesics or points in $\hyp^{p_i,q_i}$.
\end{definition}
This case is crucial from many different points of view: for example they are orbits of Cartan subgroups of $\SOpq$. In dimension $p$, the maximal ones are the only flat submanifolds among complete maximal $p$-submanifolds of $\hyp^{p,q}$ (see \cite[Section 3]{MorianiTrebeschi}). Recall that $\SOpq$ has rank $\min\{p,q+1\}$.
\subsubsection{Characterisation}
The proof follows word by word the proofs contained in \cite[Section 3]{MorianiTrebeschi} which characterises the $p$-dimensional case. We give the picture and invite the interested reader to consult \cite{MorianiTrebeschi} for details.
\begin{definition}
	The \emph{first normal bundle} of a submanifold $S\subset M$ is the image of the second fundamental form:
	\[\No_x^1S:=\mbox{span}\{\II_x(X,Y)\mid X,Y\in \Ta_xM\}\ .\]
\end{definition}
\begin{lemma}\label{lem:normalflat}
	Let $S$ be a space-like submanifold of $\Hpq$. The following are equivalent:
	\begin{enumerate}
		\item the normal bundle $\No S$ is flat, that is $\Rn=0$;
		\item for any $U,V\in\Gamma(\No S)$, $B_U$ and $B_V$ commute;
		\item for any $x\in S$, there exists an orthonormal basis $(e_1,...,e_k)$ of $\Ta_x S$ such that the matrix
		of $B_U$ with respect to this basis is diagonal, for any section $U$ of $\No S$.
	\end{enumerate}
\end{lemma}
\begin{proof}
	This generalizes \cite[Lemma~3.10]{MorianiTrebeschi}, where the result is proven in the case where $\dim(S)=p$. Their proof uses only the fact that the metric on the normal bundle is non-degenerate, hence it extends directly.
\end{proof}
\begin{proposition}\label{prop: kappa pseudo-flat}
	Let $S$ be a complete simply connected space-like $k$-submanifold in $\Hpq$ satisfying the following hypothesis:
	\begin{itemize}
		\item $S$ has time-like first normal bundle,
		\item the second fundamental form $\II$ of $S$ is parallel,
		\item the normal bundle $\No S$ is flat,
	\end{itemize}
	then $S$ is an extrinsic product of totally geodesic spaces.
\end{proposition}
\begin{remark}
	As soon as the dimension is lower than $p$, we cannot deduce simply connectedness from Remark~\ref{rem: complete and bound II}.
\end{remark}
\begin{proof}
	We sketch the main ideas of the proof, which follows almost \textit{verbatim} the proof of \cite[Proposition~3.11]{MorianiTrebeschi}, where the result is proven in the case where $\dim(S)=p$.
	
	First step: the second fundamental form commutes with the parallel transport since it is parallel.
	
	Second step: at a base point $x_0\in S$, fix an orthonormal basis $(e_i)$ of $\Ta_{x_0}\Hpq$ adapted to $S$ in the sense that $(e_1,\ldots,e_k)$ is a basis of $\Ta_{x_0}S$, and $(e_{p+1},\ldots,e_{p+q})$ is a basis of a signature $(0,q)$-subspace containing $\No^1_{x_0}S$. Denote by $B^j$ the shape operators with respect to the vectors $e_j$, for $p+1\leq j\leq p+q$. Since the normal bundle $\No S$ is flat and by Lemma \ref{lem:normalflat}, the $B^j$ commute. We can hence decompose $\Ta_{x_0}S$ into eigenspaces for the shape operators $B^j$. Thus $\Ta_{x_0}S=\oplus_{I\in\mathcal{I}} V_I$ where each $V_I$ consists of eigenvectors for every $B^j$. This decomposition does not depend on the chosen basis $(e_i)$. We extend the basis $(e_i)$ by parallel transport along radial geodesics to all $S$. Since $\II^S$ and $\No S$ are flat, the shape operators $B^j$ also extend parallelly along $S$, and hence each $V_I$ extend as a parallel distribution along $S$.
	
	Third step: use de Rham decomposition theorem (here the simply connected hypothesis is essential) to write $S$ isometrically as the product of submanifolds $S_I$, for $I\in\mathcal{I}$, tangent to the distribution $V_I$. Now the Gauss equation applied to two vectors of $V_I$ gives that the sectional curvature is constant on $S_I$. Thus $S$ is intrinsically a product of hyperbolic spaces.
	
	Last step: the normal space of a factor $S_I$ is one-dimensional, by definition of $V_I$. By Gauss equation again, the second fundamental form of $S$ is the same than that of an extrinsic product of totally geodesic spaces. Thus, using the fundamental theorem of submanifolds in a space-form, $S$ is an extrinsic product of totally geodesic spaces.
\end{proof}

\begin{comment}
\subsubsection{Pseudo flats}
\begin{definition}\label{def:pseudoflat}
	A \emph{pseudo-flat} is an extrinsic product in $\Hpq$ whose factors $M_i$ are either space-like geodesics or points in $\hyp^{p_i,q_i}$.
\end{definition}
This case is crucial from many different points of view: for example they are orbits of Cartan subgroups of $\SOpq$. In dimension $p$, the maximal ones are the only flat among complete maximal $p-$submanifolds of $\hyp^{p,q}$ (see \cite[Section 3]{MorianiTrebeschi}). Recall that $\SOpq$ has rank $\min\{p,q+1\}$.

\begin{lemma}\label{lem:dimpseudoflat}
	Let $S$ be a pseudo-flat in $\Hpq$. Then, $\dim S\le\mathrm{rank}\left(\SOpq\right)$.
\end{lemma}
\begin{proof}
	Denote by $k:=\dim S$. Since $S$ is space-like, $k\le p$.
	
	By definition, $S$ is an extrinsic product of $k$ space-like geodesic, $S=M_1\times\dots\times M_k$. Each space-like geodesic is a copy of $\hyp^1$ inside some $\R^{1,1}\subset \R^{p_i,q_i+1}$, hence a $k$-pseudo-flat is contained in a totally geodesic copy of $\hyp^{k,k-1}$ in $\Hpq$. It follows that $k-1\le q$, concluding the proof.	
\end{proof}
\end{comment}

\subsubsection{Recipe for degenerate Ricci} Let $\iota_\alpha:M\to\Hpq$ be a $p$-dimensional maximal extrinsic product. Since $M$ is a Riemannian product, its Levi-Civita connection splits as the direct sum of the Levi-Civita connections of each factor. In particular,
\begin{equation}\label{eq:joinRic}
	\Ric_M=\Ric_{M_1}\oplus\dots\oplus\Ric_{M_n},
\end{equation}
hence $\ker\Ric_M=\ker\Ric_{M_1}\oplus\dots\oplus\ker\Ric_{M_n}$.

Pseudo-flats are the only maximal $p$-submanifolds whose Ricci tensor completely vanishes (\cite[Theorem A.1]{MorianiTrebeschi}). Using Proposition~\ref{pro:maxjoin}, we have an easy recipe to construct examples of maximal $p$-submanifold in $\hyp^{p,q}$ whose Ricci tensor has non-trivial, and non-full, kernel. Indeed, let $\iota_1\colon M_1\to\hyp^{p-1,q-1}$ be any maximal $(p-1)$-submanifold, let $\iota_2\colon\R\to\hyp^{1,1}$ be a space-like geodesic. Then, choosing $\alpha=\left(\sqrt{\frac{p-1}{p}},\sqrt{\frac{1}{p}}\right)$, the extrinsic product $\iota_\alpha\colon M_1\times\R\to\hyp^{p,q+1}$ is a maximal $p$-submanifold in $\hyp^{p,q}$ and $\Ta\R$ is in the kernel of the Ricci tensor.

We deduce that, in contrast with scalar curvature, which vanishes only in the pseudo-flat case (see \cite[Theorem~A.1]{MorianiTrebeschi}), there is a large family of maximal submanifolds whose Ricci tensor admits isotropic directions. Moreover, substituting $\R$ with a pseudo-flat maximal submanifold in the above recipe (or, equivalently, iterating it), the kernel of the Ricci tensor can be made arbitrarily big.
\subsection{An intrinsic product which is not extrinsic}\label{sec: intrinsic which is not extrinsic}
We construct a family of complete maximal submanifolds which split intrinsically as Riemannian products according to Theorem \ref{TheoremB} but are not realized as extrinsic products (as in Section \ref{sec:extrinsic in Hpq}). The construction is a particular case of the one introduced in \cite[\S 4.1]{RungiEquiaffineimmersionspseudoRiemannianspaceformsa}. \\ \\
\noindent Let $p\geq 2$, and consider the pseudo-Euclidean vector space $V=\mathbb R^{p,1}\oplus\mathbb R^{p,1} $ endowed with the bilinear form
$$G((u,v),(u',v'))=\langle u,u'\rangle_{p,1}-\langle v,v'\rangle_{p,1},$$
where $\langle\cdot,\cdot\rangle_{p,1}$ denotes the standard Lorentzian product on $\mathbb R^{p,1}$. Since $G$ has signature $(p+1,p+1)$, we obtain the pseudo-hyperbolic space $\H^{p+1,p}$ as the quadric $\{v\in V\mid G(v,v)=-1\}. $ Define the immersion
\[\sigma:\mathbb R\times \H^p\to\H^{p+1,p}\ ,\quad\sigma(t,x)=(\cosh(t)x,\sinh(t)x)\ ,\]
where $\H^p\subset\mathbb R^{p,1}$ is the standard
hyperboloid.  Set $T:=\partial_t$, and let $X$ be a vector field tangent to $\H^p$. The differential of $\sigma$ is given by \[\sigma_*T=(\sinh(t)x,\cosh(t)x)\ ,\quad\sigma_*X=(\cosh(t)X,\sinh(t)X)\ . \]
Now let us define $N_X:=(\sinh(t)X,\cosh(t)X)$ and recall that for any $x\in\H^p$ and $X\in\Ta_x\hyp^p$ we have $\langle x,X_x\rangle_{p,1}=0$, since $X_x$ is tangent to the hyperboloid $\H^p$. Consequently, $G(N_X,\sigma)=0.$ Moreover, for every vector field $Y$ tangent to $\H^p$ we have
\[\begin{aligned}G(N_X,\sigma_*Y)&=\sinh(t)\cosh(t)\langle X,Y\rangle_{p,1}-\cosh(t)\sinh(t)\langle X,Y\rangle_{p,1}\\&=0\ .
\end{aligned}\]
Hence $N_X$ is tangent to the ambient quadric $\H^{p+1,p}$ and orthogonal to the tangent space of $\sigma$. Since the normal bundle of $\sigma$ has rank $p$, the vectors $N_X$, as $X$ varies in $\Gamma(\Ta \H^p)$, generate the normal bundle at any given point. As a consequence we obtain that the induced metric splits as $g_{\Ta}=\mathrm dt^2\oplus g_{\H^p}$ and therefore is positive-definite and complete.

We now compute the second fundamental form of the immersion. Let $D$ denote the flat connection of $(V,G)$ and $\bar\nabla$ the Levi-Civita connection of $\H^{p+1,p}$. Since $\H^{p+1,p}$ is realized as the quadric $G(v,v)=-1$, we have the standard decomposition \begin{equation}\label{eq: Gauss equation for H^{p+1,p} in V}D_Z\jmath_*W=\jmath_*\big(\bar\nabla_Z W\big)+G(Z,W)\jmath \end{equation} for tangent vector fields $Z,W$ on $\H^{p+1,p}$ where $\jmath:\H^{p+1,p}\to V$ is the inclusion.  Moreover, since $g_{\Ta}$ is a product metric, its Levi--Civita connection, which we denote by $\nt$, satisfies $\nt_T T=0$, $\nt_X Y=\nabla^{\H^p}_X Y$, and $\nt_X T=\nt_T X=0$ for every $X,Y\in\Gamma(\Ta\H^p)$. The component of $\II$ along the $T$-direction is given by  $$\II(T,T)=\bar\nabla_T\sigma_*T-\sigma_*\big(\nt_TT\big)=D_T \sigma_*T-G(\sigma_* T,\sigma_* T)\sigma=0,$$ where in the second equality we used Equation \eqref{eq: Gauss equation for H^{p+1,p} in V} and $\nt_TT=0$, while in the third one, we used the explicit expression for $\sigma_*T$ obtained above.\footnote{Notice that the same conclusion could also be reached by observing that, for every $x\in\H^p$, the curve $t\mapsto\sigma(t,x)$ is a geodesic in $\H^{p+1,p}$ joining the points at infinity $(x,x)$ and $(x,-x)$} Before computing the component of $\II$ along tangential direction to $\H^p$ we first need to recall that the standard hyperboloid $\iota:\H^p\to\mathbb R^{p,1}$ satisfies
$$D_X^{\mathbb R^{p,1}}\iota_*Y=\iota_*\big(\nabla_X^{ \H^p}Y\big)+g_{\H^p}(X,Y)\iota\ .$$
It follows that
\begin{equation}\label{eq: intrinsic product flat levi civita}\begin{aligned}D_X\sigma_*Y&=\big(\cosh(t)D_X^{\mathbb R^{p,1}}Y,\sinh(t)D_X^{\mathbb R^{p,1}}Y\big)\\&=\sigma_*(\nabla_X^{\H^p}Y)+g_{ \H^p}(X,Y)\sigma\ .\end{aligned}\end{equation}
As a consequence $$\begin{aligned}\II(X,Y)&=\bar\nabla_X\sigma_*Y-\sigma_*\big(\nt_XY\big)\\&=D_X\sigma_*Y-G(\sigma_*X,\sigma_*Y)\sigma-\sigma_*\big(\nabla_X^{\H^p}Y\big) \\ &=0\ ,
\end{aligned}$$ where in the last equality we used that $\sigma^*G|_{\Ta\H^p}=g_{\H^p}.$ Finally, regarding the mixed component of $\II$, we obtain $$\begin{aligned}
	\II(T,X)&=\bar\nabla_T\sigma_*X-\sigma_*\big(\nt_TX\big) \\ &=D_T\sigma_*X-G(\sigma_*T,\sigma_*X)\sigma \\ &=D_T\big(\cosh(t)X,\sinh(t)X\big) \\ &=N_X\ .
\end{aligned}$$
Thus, $\II(T,X)\neq 0$, $\II$ is not adapted to the decomposition $\mathbb{R}\times\H^p$ determined by the kernel of the Ricci tensor (see Theorem \ref{TheoremB}), and by Lemma \ref{lem:adaptedII} $\sigma$ is not an extrinsic product whenever $p\geq 2$.
\begin{remark}When $p=1$, the immersion $\sigma$ is the classical
	flat maximal surface in $\H^{2,1}$, also known
	as the Barbot surface (see \cite{BarbotDeformationsFuchsianAdSrepresentationsarequasiFuchsian} and also \cite{BonsanteMaximalsurfacesuniversalTeichmullerspace, LabourieQuasicirclesquasiperiodicsurfacespseudohyperbolicspacesa, MorianiPolygonalsurfacespseudohyperbolicspacesa}). Unlike the case $p\geq 2$, it is an extrinsic product. Indeed, the induced metric $g_{\Ta}=\mathrm dt^2+\mathrm ds^2$ is flat, and the orthogonal directions $\partial_t+\partial_s$ and $\partial_t-\partial_s$ satisfy
	$$\II(\partial_t+\partial_s,\partial_t-\partial_s)=0.$$
	These directions define an alternative product decomposition, with respect to which $\sigma$ is an extrinsic product.\end{remark}

	\section{Ricci curvature and structure theorem for maximal submanifolds}\label{section:mainresults}
\noindent This section is devoted to the proof of Theorem \ref{TheoremA} and Theorem \ref{TheoremB}. We begin in Section~\ref{sec: viscosity solutions} by recalling the theory of PDEs in the barrier and viscosity senses, together with the maximum principles that will be fundamental to our approach. Subsequently, given a maximal $p$-submanifold $M$ in $\Hpq$, we introduce the function $\Phi_k$, whose value at a point $x$ is the sum of the $k$ largest eigenvalues of the symmetric bilinear form $\Ric_M(x)$, for any $k=1,\ldots, p$. Being the functions $\Phi_k$ continuous but not smooth, we then use the viscosity PDE theory to show that the viscosity Omori-Yau principle can be applied in this context. As a consequence, we obtain that $\Phi_1$ is non-positive, which is equivalent to the fact that maximal submanifolds have non-positive Ricci curvature, proving Theorem \ref{TheoremA} (see Section \ref{sec: proof of Theorem A}). Furthermore, using the viscosity strong maximum principle, we prove that $\Phi_k$ can only vanish identically, and therefore $\ker(\Ric_M)$ is a parallel sub-bundle, which leads to the proof of Theorem \ref{TheoremB} (see Section \ref{sec: proof of Theorem B}). Finally, in Section~\ref{subsubsec: smoothing aux functions}, we prove the key differential inequality from which our main results follow. Since the proof is rather technical, we have chosen to place it at the end of the section.
%A similar, though more involved, strategy was employed by Calabi in the setting of hyperbolic affine hyper-spheres (\cite[\S 5]{CalabiCompleteaffinehyperspheres}). By showing that each $\Phi_k$ can only vanishes identically, we deduce that $\ker\Ric$ is a parallel subbundle, which leads to the proof of Theorem \ref{TheoremB}.
%	The general strategy of the proof follows that of Calabi \cite[Lemma 5.2]{CalabiCompleteaffinehyperspheres}, although our setting is different (see also \cite[Proposition 3.42]{LiGlobalaffinedifferentialgeometryhypersurfaces}). 

\subsection{Viscosity solutions and Omori--Yau principle}\label{sec: viscosity solutions}
Let \((M,g)\) be a Riemannian manifold, and let \(\Delta\) denote the induced Laplace--Beltrami operator acting on \(C^2\) functions. Let us denote by $\mathrm{USC}(M)$ the space of upper semi-continuous functions on $M$.
\subsubsection{Barrier and viscosity solutions} The notion of barrier solution that we shall need is the following.

\begin{definition}\label{def: barrier sense}
	Let \(G:\mathbb{R}\to\mathbb{R}\) be a continuous function. We say that a function \(f\) in \(\mathrm{USC}(M)\) satisfies the inequality
	\(\Delta f\ge G(f)\)
	in the \emph{barrier sense} if, for every point \(x_0\) in \(M\) and every positive number \(\varepsilon\), there exists a neighbourhood \(N_{x_0,\varepsilon}\) of \(x_0\) in \(M\) and a \(C^2\) function \(\bar{f}_\varepsilon\) defined on \(N_{x_0,\varepsilon}\) such that:
	\begin{itemize}
		\item[(i)] \(f(x)-\bar{f}_\varepsilon(x)\ge f(x_0)-\bar{f}_\varepsilon(x_0)=0\) for every point \(x\) in \(N_{x_0,\varepsilon}\);    \item[(ii)] \(\bar{f}_\varepsilon\) satisfies the inequality
		\(\Delta\bar{f}_\varepsilon\ge G(\bar{f}_\varepsilon)-\varepsilon\)
		at \(x_0\).
	\end{itemize}
\end{definition}
Another important notion that we shall need is that of viscosity solutions.
\begin{definition}\label{def: viscosity sense}
	Let \(G:\mathbb{R}\to\mathbb{R}\) be a continuous function. We say that a function \(f\) in \(\mathrm{USC}(M)\) satisfies the inequality
	\(\Delta f\ge G(f)\)
	in the \emph{viscosity sense} if, for every point \(x_0\) in \(M\) and every \(C^2\) function \(\varphi\) defined in a neighbourhood of \(x_0\) such that \(f(x)-\varphi(x)\le f(x_0)-\varphi(x_0)=0\),
	one has
	\(\Delta\varphi \ge G(\varphi)\) at $x_0$.
\end{definition}

\begin{remark}
	One can check that the barrier notion and the viscosity notion coincide with the classical notion for $C^2$ functions. Thus for a $C^2$ function $f$, we only say that $f$ satisfies $\Delta f\geq G(f)$.
\end{remark}

\noindent It is known to experts that every solution in the barrier sense is also a solution in the viscosity sense (see \cite[Equation (21)]{Gamabarrierprincipleinfinityvarifoldsboundedmeancurvature} for a comment on this matter). However, since we were unable to find an explicit statement of this result in the literature, we include a proof for completeness.

\begin{lemma}\label{lem: barrier sense implies viscosity sense}
	Let \((M,g)\) be a Riemannian manifold, and let \(G:\mathbb{R}\to\mathbb{R}\) be a continuous function. Let \(f\)be a function in \(\mathrm{USC}(M)\) and assume that \(f\) satisfies \(\Delta f\ge G(f)\) in the barrier sense. Then \(f\) satisfies \(\Delta f\ge G(f)\) in the viscosity sense.
\end{lemma}

\begin{proof}
	Let \(x_0\) be a point in \(M\) and let \(\varphi\) be a \(C^2\) function defined in a neighbourhood of \(x_0\) such that \(f(x)-\varphi(x)\le f(x_0)-\varphi(x_0)=0\). Fix a positive constant $\varepsilon$. By the barrier assumption, there exists a \(C^2\) function \(\bar f_\varepsilon\), defined in a neighbourhood of \(x_0\), such that \(\bar f_\varepsilon\le f\), \(\bar f_\varepsilon(x_0)=f(x_0)\), and \(\Delta\bar f_\varepsilon(x_0)\ge G(\bar f_\varepsilon(x_0))-\varepsilon\). Hence, up to restricting the neighbourhood, we have \(\bar f_\varepsilon\le f\le \varphi\), with all three functions coinciding at \(x_0\). In particular, the function \(\varphi-\bar f_\varepsilon\) attains a local minimum at \(x_0\). This implies that \(\Delta(\varphi-\bar f_\varepsilon)(x_0)\ge 0\) and thus \(\Delta\varphi(x_0)\ge \Delta\bar f_\varepsilon(x_0)\). Using the differential inequality satisfied by the barrier function, we obtain \(\Delta\varphi(x_0)\ge G(\bar f_\varepsilon(x_0))-\varepsilon\). Since \(\bar f_\varepsilon(x_0)=f(x_0)=\varphi(x_0)\), we deduce that \(\Delta\varphi(x_0)\ge G(\varphi(x_0))-\varepsilon\). By the arbitrariness of \(\varepsilon\), we obtain \(\Delta\varphi(x_0)\ge G(\varphi(x_0))\). Finally, since this holds for any \(C^2\) test function \(\varphi\) such that \(f(x)-\varphi(x)\le f(x_0)-\varphi(x_0)=0\), we conclude that \(f\) satisfies \(\Delta f\ge G(f)\) in the viscosity sense.
\end{proof}

\subsubsection{Omori--Yau maximum principle}

We first introduce some notation and spaces that will be used throughout the rest of the section. Consider the space
\begin{equation}\label{eq:FM}
	J^2M:=(M\times\mathbb{R})\times_M \Ta^*M\times_M \operatorname{Sym}^2(\Ta^*M),
\end{equation}
of abstract 2-jets over $M$, where $\times_M$ denotes the fibre product over $M$. We endow \(J^2 M\) with its natural fibre bundle topology. More precisely, a sequence $((x_n,t_n,l_n,A_n))_{n\in\mathbb{N}}$ converges to $(x,t,l,A)$ if and only if $x_n\to x$ in $M$, $t_n\to t$ in $\mathbb{R}$, and $l_n\to l$ and $A_n\to A$ in any local trivialization of the corresponding bundles. Now let \(f\) be a function in \(\mathrm{USC}(M)\) and $x_0$ be a point in $M$. The set of second-order jets of \(f\) at \(x_0\), denoted by \(J^{2,+}f(x_0)\), is the set of pairs
\((l,A)\) in \(\Ta_{x_0}^*M\times \mathrm{Sym}^2(\Ta_{x_0}^*M)\)
for which there exists a $C^2$-function \(\varphi\), defined in a neighbourhood of \(x_0\), such that 
\begin{itemize}
	\item \(f(x)-\varphi(x)\le f(x_0)-\varphi(x_0)=0\) ;
	\item \(l=d\varphi_{x_0}\) ;
	\item  \(A=\nabla^2\varphi_{x_0}\) .
\end{itemize} We now consider the subset $\mathcal{G}_f:=\{(x,f(x),l,A)\in J^2 M\mid (l,A)\in J^{2,+}f(x)\}$, which admits a natural projection onto $M$ whose fibre over a point $x\in M$ is naturally identified with $J^{2,+}f(x)$. We define the closure of $J^{2,+}f(x)$ in the viscosity sense by \[\overline{J}^{2,+}f(x):=
\{(l,A)\in\Ta_x^*M\times\operatorname{Sym}^2(\Ta_x^*M)\mid (x,f(x),l,A)\in\overline{\mathcal{G}_f}\},\] where $\overline{\mathcal{G}_f}$ denotes the closure of $\mathcal{G}_f$ with respect to the topology on \(J^2 M\) described above (see \cite[\S 2]{PengZhou} and \cite[\S 2]{CrandallUsersguideviscositysolutionssecondorderpartialdifferentialequations}).

\begin{theorem}[Viscosity Omori--Yau maximum principle]\label{thm:omoriyau}
	Let \((M,g)\) be a complete Riemannian manifold whose Ricci curvature is bounded from below. Let \(f\) be a function in \(\mathrm{USC}(M)\) bounded from above. Then for every positive number \(\varepsilon\) there exist a point \(x_\varepsilon\) in \(M\) and
	\((l_\varepsilon,A_\varepsilon)\) in \(\overline{J}{}^{2,+}f(x_\varepsilon)\)
	such that \begin{itemize}
		\item[(i)]\(f(x_\varepsilon)\ge \sup_M f-\varepsilon\) ;
		\item[(ii)]\(|l_\varepsilon|<\varepsilon\) ;
		\item[(iii)]\(\operatorname{tr}_g(A_\varepsilon)\le \varepsilon\) . \end{itemize}
\end{theorem}
\noindent The proof of the result just stated can be found as a special case of \cite[Proposition 1.20, point (ii)]{MariPessoa}, where the authors refer to it as the strong Laplacian principle in the viscosity sense; see also \cite[Theorem 1.30]{MariPessoa}. A more general result, although not needed for our purposes, can be found in \cite[Theorem 5.2]{PengZhou}, where the authors prove an Omori--Yau principle in the viscosity sense and apply it to sums of functions. The consequence that will be relevant for us is the following generalised maximum principle.
\begin{corollary}\label{cor: consequence of Omori-Yau}
	Let \((M,g)\) be as in the previous theorem, \(f\) be a function in \(\mathrm{USC}(M)\) bounded from above and $G\colon\mathbb{R}\to\mathbb{R}$ be a continuous function. If \(f\) satisfies
	\(\Delta f\ge G(f)\)
	in the viscosity sense, then
	\(G(\sup_M f)\le 0\).
\end{corollary}

\begin{proof}
	By the viscosity Omori--Yau maximum principle, for any \(\varepsilon>0\) there exist \(x_\varepsilon\in M\) and
	\((p_\varepsilon,A_\varepsilon)\in \overline{J}{}^{2,+}f(x_\varepsilon)\)
	such that \(f(x_\varepsilon)\ge \sup_M f-\varepsilon\)
	and \(\operatorname{tr}_g(A_\varepsilon)=\Delta\varphi(x_\varepsilon)\le \varepsilon\). Since \(f\) satisfies \(\Delta f\ge G(f)\) in the viscosity sense, every element of the second-order jets satisfies \(\operatorname{tr}_g(A_\varepsilon)=\Delta\varphi(x_\varepsilon)\ge G(f(x_\varepsilon))\).
	Therefore \(G(f(x_\varepsilon))\le \varepsilon\). Letting \(\varepsilon\to 0\), and using the continuity of \(G\), we obtain \(G(\sup_M f)\le 0\).
\end{proof}

\subsubsection{Strong maximum principle}
In addition to the viscosity Omori--Yau maximum principle, we shall also need a strong maximum principle in this setting, which we now recall. Let $(M,g)$ be a connected Riemannian manifold. We  denote by $\tilde{J}^2 M$ the open dense subset of 2-jets \(J^2 M\) such that, at $x\in M$,
\[\tilde{J}^2_x M = \{(s,l,A)\in J^2_x M\ |\ l\neq 0\}\ .\]

\begin{theorem}[Viscosity Strong Maximum Principle]\label{thm:viscositystrongmaxprinciple}
	Let $F:\tilde{J}^2 M\to \R$ be a proper, lower semi-continuous operator which is uniformly elliptic and homogeneous. Let $f$ be an upper semi-continuous function that is a viscosity sub-solution of $F$, that is $F(J^{2,+}f(x))\leq 0$ for all $x$ in $M$. If $f$ achieves a non-negative maximum in $M$, then $f$ is constant.
\end{theorem}

\begin{remark}
	In fact, this is a weaker version of \cite[Theorem 4.2]{GoffiPediconi}: in the original version, $F$ is only required to be \emph{lower partially elliptic} and having the \emph{lower scaling property}, \cite[Section 3.1]{GoffiPediconi}. In \cite[Lemma 3.4]{GoffiPediconi}, it is proven that being uniformly elliptic implies partial ellipticity, and that being homogeneous implies the lower scaling property.
	
	Also remark that the Theorem is stated for $F$ taking only functions in $\tilde{J}^2M$, thus with non-vanishing differential. Indeed, to show that a function $f$ satisfies the Viscosity Strong Maximum Principle, it suffices to verify the differential inequality in the viscosity sense at every point $x_0$ and test function $\varphi$ with $\mathrm d\varphi(x_0)\neq 0$ (see \cite[Remark 3.2]{GoffiPediconi}).
\end{remark}

\begin{corollary}\label{cor:Fkstrongmax}
	Let $p$ be a positive integer. The operator $F$ defined by
	\[F : (x,f,df,\nabla^2f)\mapsto 2p f-\trace_g(\nabla^2 f)\]
	satisfies the Viscosity Strong Maximum Principle, being $\nabla^2f$ the Hessian of $f$.
\end{corollary}
\begin{proof}
	The operator $F$ is lower semi-continuous, it is proper because increasing in the second argument and decreasing in the last argument. It is also lower partially elliptic because the Laplace-Beltrami operator  is uniformly elliptic. Finally, $F$ is 1-homogeneous, thus it satisfies the hypothesis of the previous theorem.
\end{proof}

\subsection{Eigenvalues of the Ricci tensor}\label{sec: proof of Theorem A}
Let now \((M,g_\Ta)\) be a complete maximal \(p\)-submanifold in \(\Hpq\). The second fundamental form \(\II\) is traceless and is harmonic when regarded as a \(1\)-form with values in \(\Ta^*M\otimes\No M\), where \(\No M\) denotes the normal bundle of $M$ (see Proposition \ref{prop: II harmonic 1 form}). As shown in Subsection \ref{subsec: Ricci curvatura maximal submanifolds}, the Ricci curvature of the induced metric, for \(X\), \(Y\in\Gamma(\Ta M)\), is given by
\begin{equation}\label{eq: Ricci equation main result}
	\Ric_M(X,Y) = -(p-1)g_\Ta(X,Y) + \left\langle \mathrm{II}(X,\cdot),\mathrm{II}(Y,\cdot) \right\rangle_{\Ta^*M\otimes\No M}\ ,
\end{equation}
where $\langle\cdot,\cdot\rangle_{\Ta^*M\otimes\No M}=g_{\Ta^*}\otimes(-g_\No)$ on $\Ta^*M\otimes\No M$. Define, for all $k\in\{1,\ldots,p\}$, the function $\Phi_k\colon M\to\R$ by:
\begin{equation}\label{eq:def Fk}
	\Phi_k(x):=\max_{W\in\grass_k(\Ta_xM)}\trace_{g_M}\Ric_M|_{W\times W}\ .
\end{equation}
\noindent Let $W$ be a $k$-subspace in $\Ta_x M$ so that $\Phi_k(x)=\trace(\Ric_M|_{W\times W})$, and let $(e_i)_{i=1}^p$ be an orthonormal basis of $\Ta_x M$ adapted to $W$. Then, it follows from Formula \eqref{eq: Ricci equation main result} that, denoting $\|\cdot\|$ the norm associated with $\scal{\cdot}{\cdot}$:
\begin{equation}\label{eq: formula phi_k}
	\Phi_k(x)=-k(p-1)+\sum_{i=1}^k\|\II(e_i,\cdot)\|_{\Ta^*M\otimes\No M}^2\ .
\end{equation}
In particular, 
\begin{align}
	\Phi_1(x) & =\sup_{ v\in\Ta^1_xM}\Ric_x(v,v) = -(p-1) + \sup_{ v\in\Ta^1_xM} \|\II_x(v,\cdot)\|_{\Ta_x^*M\otimes\No_x M}^2\ , \label{eq: formula Phi1}\\
	\Phi_p(x) & =\trace\Ric_M(x)=\Scal_M(x)=-p(p-1) + \|\II_x\|_{\Ta^*M\otimes\Ta^*M\otimes\No M}^2\ .\label{eq: formula Phip}
\end{align}
\begin{remark}\label{rem: Phi bounded}
	A result of Ishihara \cite[Theorem 1.2]{Ishihara} (recently sharpened in \cite[Theorem B]{MorianiTrebeschi}) shows that the norm of the second fundamental form is bounded by a constant depending only on \(p\) and \(q\). This determines a universal bound from above for the function $\Phi_k$ for any $k=1,\dots,p$.
\end{remark}
\noindent Notice that the functions $\Phi_k$ are continuous: indeed, the function $$\Phi(W):=\trace_{g_M}\Ric_M|_{W\times W}$$ is a smooth function on the bundle $\grass_k(T_M)$, which is isomorphic to $\grass_k(\R^p)\times M$ since $M$ is contractible, and $\Phi_k$ is the maximum over the first coordinate, which is compact. However, they fail to be smooth. For this reason, we would like to apply the maximum principles in the viscosity sense developed in the previous section. To this end, we will construct barriers for the functions $\Phi_k$ and show that they satisfy a certain PDE in the barrier sense. By applying Lemma~\ref{lem: barrier sense implies viscosity sense}, we then obtain the following result.
\begin{lemma}\label{lem:Phi diff ineq}
	For any $k=1,\dots,p$, the function $\Phi_k$ satisfies the following differential inequality in the viscosity sense
	\begin{equation}\label{eq: Delta Phi k }\Delta\Phi_k\ge2p\Phi_k.\end{equation}
\end{lemma}
\noindent We postpone the proof of the above lemma to Section \ref{sec: proof of Theorem B} in order not to give too much details at this stage of the argument. The consequence we are interested in here is the following.
\begin{corollary}\label{cor: Phi vanishes identically}
	For any $k=1,\dots,p$, the function $\Phi_k$ is non-positive. Moreover, if $\Phi_k(x)=0$ at some point $x\in M$, then $\Phi_k$ vanishes identically.
\end{corollary}
\begin{proof}
The functions $\Phi_k$ are continuous and bounded from above by Remark~\ref{rem: Phi bounded}. By the viscosity Omori-Yau maximum principle (Corollary \ref{cor: consequence of Omori-Yau}), \(\sup_M\Phi_k\le0\). Moreover, by the viscosity strong maximum principle (Corollary \ref{cor:Fkstrongmax}), $\Phi_k$ can only achieve the supremum identically, concluding the proof.
\end{proof}
\noindent At this point, we can prove the first main result of the paper.
\begin{proof}[Proof of Theorem \ref{TheoremA}]
By definition, $\Phi_1(x)=\sup_{v\in\Ta^1_xM}\Ric_M(v,v)$ (see Equation \eqref{eq: formula phi_k}), and by Corollary \ref{cor: Phi vanishes identically} we know that $\Phi_1\le 0$.
\end{proof}

\begin{remark}\label{rem: sec non positive maximal submanifolds}
	When the complete maximal $p$-submanifold has parallel second fundamental form, namely $\nabla_X\mathrm{II}=0$ for every $X\in\Gamma(\Ta M)$, a direct computation using the Gauss equation shows that the Riemann curvature tensor $R^{\mathrm{\Ta}}$ is parallel as well. In particular, $(M,g_{\mathrm{\Ta}})$ is a simply connected locally symmetric Riemannian manifold with non-positive Ricci curvature, and hence it is in fact a Riemannian symmetric space. By the classification of Riemannian symmetric spaces, it has no factor of compact type and therefore splits as a product of a Euclidean factor and symmetric spaces of non-compact type. In particular, its sectional curvature is non-positive.
\end{remark}

\subsection{Proof of Theorem \ref{TheoremB}} \label{sec: proof of Theorem B} The aim of this section is twofold: on the one hand, we will provide the proof of Lemma~\ref{lem:Phi diff ineq}, which was left out of the previous section; on the other hand we want to prove the second main result of the paper, namely Theorem~\ref{TheoremB}. We begin by explaining the main strategy for constructing barriers for the functions $\Phi_k$ introduced in the previous section. This strategy is inspired by the ideas of Calabi in the context of hyperbolic affine hyper-spheres (\cite{CalabiCompleteaffinehyperspheres}).  
\\ \\
We associate to each unit tangent vector $(x_0,\eta_0)\in\Ta^1M$, a smooth function defined in a neighbourhood of $x_0$. Here is the recipe: denote by $\eta$ the (local) vector field obtained by parallel transport of $\eta_0$ along radial geodesics from $x_0$, and define the function
\begin{equation}\label{eq:defpsi}
	\psi_{(x_0,\eta_0)}:=\sum_{i=1}^p\|\II(\eta,e_i)\|^2=\Ric(\eta,\eta)+(p-1)\ .
\end{equation}
\begin{lemma}\label{lem:DiffIneqDeltaPsi}
For any $\eta_0\in\Ta^1_{x_0}M$, the function $\psi=\psi_{(x_0,\eta_0)}$ satisfies, at $x_0$:
	\[\Delta\psi\geq 2p\bigg(\frac{\psi^2}{p-1}-\psi\bigg)+\|\nabla\II(\eta,\cdot)\|^2+\sum_{\alpha,\beta}\|[B^\alpha,B^\beta]\eta\|^2 \ .\]
\end{lemma}
\noindent This is the fundamental inequality that allows us to apply the various maximum principles. Its proof is rather technical, and for this reason we have decided to postpone it entirely to Section~\ref{subsubsec: smoothing aux functions}. For the moment, we obtain the following immediate consequence.
\begin{corollary}\label{cor:linearPDE}
	For every $(x_0,\eta_0)$, the function $\psi:=\psi_{(x_0,\eta_0)}$ satisfies, at $x_0$:
	\begin{align*}
		\Delta\psi\ge 2p(\psi-(p-1))\ .
	\end{align*}
\end{corollary}
\begin{proof}
	By Lemma \ref{lem:DiffIneqDeltaPsi}, we have at $x_0$:
	\[\Delta\psi\ge \frac{2p}{p-1}\psi(\psi-(p-1))\ .\]
	Now for any real number $a$,
	\[\psi(\psi-a)=(\psi-a+a)(\psi-a)=(\psi-a)^2+a(\psi-a)\ge a(\psi-a)\ ,\]
	which concludes the proof by substituting $a=p-1$.
\end{proof}
\noindent As already mentioned at the beginning, we can complete the proof of Theorem \ref{TheoremA} by showing that Equation \eqref{eq: Delta Phi k } holds in the viscosity sense. 
\begin{proof}[Proof of Lemma \ref{lem:Phi diff ineq}]
Fix a point $x_0$ in $M$, and denote by $W_0$ the tangent $k$-plane realizing $\Phi_k(x_0)$. Take an orthonormal basis $\left(\eta_{0,1},\dots,\eta_{0,k}\right)$ of $W$, define $\psi_j:=\psi_{(x,\eta_{0,j})}$, as in Equation \eqref{eq:defpsi}. Then, the function
\[\phi_k(x)=-k(p-1)+\sum_{j=1}^k\psi_j(x)=-k(p-1)+\sum_{j=1}^k\sum_{i=1}^p\|\II(\eta_j,e_i)\|^2\ \]
is smooth and satisfies $\Phi_k(x)-\phi_k(x)\geq \Phi_k(x_0)-\phi_k(x_0)=0$. By Corollary~\ref{cor:linearPDE},
\begin{align*}
	\Delta \phi_k(x_0)=&\sum_{j=1}^k \Delta\psi_j(x_0)\ge\sum_{j=1}^k\left(2p\left(\psi_j(x_0)-(p-1)\right)\right)\\
	&=2p\left(\sum_{j=1}^k\psi_j(x_0)-k(p-1)\right)=2p \phi_k(x_0)\ .
\end{align*}
Since the point $x_0$ was arbitrary, 
\[\Delta\Phi_k\geq 2p\Phi_k\]
in the barrier sense, and hence in the viscosity sense (see Lemma \ref{lem: barrier sense implies viscosity sense}).
\end{proof}
\subsubsection{The kernel of the Ricci tensor}
We now turn to the proof of Theorem~\ref{TheoremB}. We first need the following technical result whose proof follows arguments of \cite[Lemma 3.2]{PetersenclassificationgradientRiccisolitons}. 
\begin{corollary}\label{cor:KerRicParallel}
	Let $M$ be a complete maximal space-like $p$-submanifold of $\Hpq$. Then, $\ker(\Ric_M)$ is a parallel sub-bundle of $\Ta M$.
\end{corollary}
\begin{proof}
	By definition, 
	\begin{itemize}
		\item the function $\Phi_1$ is non positive if and only if $\Ric_M\le0$;
		\item the function \(\Phi_k\) vanishes at $x$ if and only if $\Ta_xM$ contains a $k$-plane which is totally isotropic for the symmetric bilinear form $\Ric_M|_{\Ta_xM\times\Ta_xM}$.
	\end{itemize} 
	Since by Corollary~\ref{cor: Phi vanishes identically} the $\Phi_k$'s can only vanish identically, $\Ric_M$ has constant rank, hence its kernel forms a smooth sub-bundle of $\Ta M$.
	
	We want to show that $\ker(\Ric_M)$ is parallel.\\
	First, we need to prove that $\Delta\Ric_M$ vanishes identically on $\ker(\Ric_M)$. Take a unit vector $\eta_0$ in $\ker(\Ric_M)|_{x_0}$, and extend it parallelly along radial geodesics to a local vector field $\eta$. By construction, $\nabla\eta(x_0)=0$ and $\Delta\eta(x_0)=0$. Thus
	\[(\Delta\Ric_M)(\eta_0,\eta_0)=\Delta(\Ric_M(\eta,\eta))(x_0)=\Delta\phi_1(x_0)\ ,\]
	where $\phi_1:=\Ric_M(\eta,\eta)$. Now, by Corollary \ref{cor:linearPDE}, $\Delta\phi_1\geq2p\phi_1$, and by Theorem \ref{TheoremA} $\phi_1\leq 0$. Thus, we have, since $\phi_1(x_0)$ is a maximum of $\phi_1$:
	\[0\geq\Delta\phi_1(x_0)\geq 2p\phi_1(x_0)=0\ ,\]
	hence $\Delta\phi_1(x_0)=0$ and thus $(\Delta\Ric_M)(\eta_0,\eta_0)=0$. Finally $\Delta\Ric_M$ vanishes on $\ker(\Ric_M)$.
	
	To conclude, let $s$ be a section of \(\ker\Ric_M\). We have, taking an orthonormal basis $(e_1,\dots,e_n)$:
	\begin{align*}
		0=\left(\Delta\Ric_M\right)(s,s)&=\Delta\left(\Ric_M(s,s)\right)-4\sum_{i=1}^p\nabla_{e_i}\Ric_M\left(\nabla_{e_i}s,s\right)\\
		&\quad+2\Ric_M\left(\Delta s,s\right)+2\sum_{i=1}^p\Ric_M\left(\nabla_{e_i}s,\nabla_{e_i}s\right)\\
		&= 2 \sum_{i=1}^p \Ric_M\left(\nabla_{e_i}s,\nabla_{e_i}s\right)\ . & \text{( \(\Ric_M(\cdot,s)\equiv 0\))}
	\end{align*}
	Since $\Ric_M$ is non-positive (by Theorem \ref{TheoremA}), it follows that
	\[\Ric_M\left(\nabla_{e_i}s,\nabla_{e_i}s\right)=0\ ,\qquad\forall i=1,\dots,p \ ,\]
	namely $\nabla s\in\Gamma\left(\ker\Ric_M\right)$, hence $\ker\Ric_M$ is a parallel sub-bundle, concluding the proof.
\end{proof}

\subsubsection{Structure decomposition of maximal submanifolds}
\begin{reptheoremABC}{TheoremB}
	Let $M$ be a complete maximal $p$-submanifold of $\Hpq$. Then $M$ is isometric to $\R^k\times M_1$, where $k=\dim\ker(\Ric_M)$ and $M_1$ is a Ricci-negative submanifold. Moreover, each factor $\R^k\times\{y\}$ is included in $\Hpq$ as a pseudo-flat.
\end{reptheoremABC}
\begin{proof}
	If $\Ric_M$ is negative definite, there is nothing to prove. Otherwise, $\ker\Ric_M$ is a parallel sub-bundle by Corollary \ref{cor:KerRicParallel}, and so its orthogonal complement is parallel, as well. Since $M$ is simply connected (see Remark \ref{rem: complete and bound II}) de Rham decomposition theorem applies, and $M$ is isometric to $L\times M_1$, for $L$ and $M_1$ totally geodesic submanifolds of $M$ tangent to the distributions $\ker\Ric_M$ and $(\ker\Ric_M)^\perp$, respectively.
	
	Since $\Ric_M=\Ric_L\oplus\Ric_{M_1}$ is non-positive, it is clear that $M_1$ is Ricci negative. To conclude the proof, we need to show that the submanifold $L_y:=L\times\{y\}$ is a pseudo-flat, for any $y\in M_1$. 
	
	By construction, $L_y:=L\times\{y\}$ is a totally geodesic submanifold in $M$, hence $\II_{L_y}=\II_M|_{\Ta L_y}$ has time-like image. Moreover, $L$ is diffeomorphic to $\R^k$, thus simply connected.
	
	For $\left(x_0,\eta_0\right)\in\Ta L=\ker\Ric_M$, define $\psi:=\psi_{(x_0,\eta_0)}$ as in \eqref{eq:defpsi}. By Lemma~\ref{lem:DiffIneqDeltaPsi}, we have
	\begin{equation}\label{eq:IIparallelNflat}
		0\ge\Delta\psi(x_0)\geq\|\nabla\II(\eta_0,\cdot)\|^2+\sum_{\alpha,\beta}\|[B_{u_\alpha},B_{u_\beta}]\eta_0\|^2\ ,
	\end{equation}
	hence the whole right hand side identically vanishes. Since $\eta_0$ was arbitrary, the second fundamental form is parallel restricted to $\Ta L_y$, and the normal bundle of $L_y$ is flat (Lemma \ref{lem:normalflat}). Since $L_y$ is complete and simply connected, we can apply Proposition \ref{prop: kappa pseudo-flat}, hence $L_y$ is an extrinsic product of totally geodesic spaces. Being $L_y$ Ricci-flat, it cannot contain factors of dimension greater than 1, therefore it is a $k$-dimensional pseudo-flat. The point $y\in M$ was arbitrary, hence we conclude the proof. 
\end{proof}
\begin{remark}
In \cite[Theorem 2]{CheegersplittingtheoremmanifoldsnonnegativeRiccicurvature}, Cheeger and Gromoll showed that a complete Riemannian manifold with non-negative Ricci curvature splits isometrically as the product of a Euclidean space and a factor containing no lines. Clearly, their result does not apply to our setting, but it is interesting to observe that an analogous splitting holds for the special class of Riemannian manifolds with non-positive Ricci curvature considered in this paper. Moreover, in our case, the non Euclidean factor has strictly negative Ricci curvature.
\end{remark}
\begin{corollary}\label{CorollaryC}
Let $M$ be a complete maximal $p$-submanifold in $\Hpq$. Then 
\[\dim\ker(\Ric_M)\le\min\{p,q+1\}=\mathrm{rank}\left(\SOpq\right)\ .\]

Moreover, either \(\dim\ker(\Ric_M)\le\min\{p-2,q\}\) or $M$ is flat.  	
\end{corollary}
	\begin{proof}
	Denote by $k:=\dim\ker\Ric_M$. Clearly, \(k\le\dim M=p\). Since the kernel is parallel, all computations can be carried out pointwise: fix a point $x\in M$, let $(e_1,\dots e_k)$ be an orthonormal basis $\ker\Ric_M$, and complete it to an orthonormal basis $(e_1,\dots e_p)$ of $T_x M$. By \cite[Theorem A]{MorianiTrebeschi}, $\Scal_M\le pq-p(p-1)$, hence
	\begin{align*}
		pq-p(p-1)&\ge\Scal_M=\sum_{i=1}^k\underbrace{\Ric_M(e_i,e_i)}_{=0}+\sum_{i=k+1}^p\underbrace{\Ric_M(e_i,e_i)}_{\ge-(p-1)}\ge -(p-k)(p-1)\ .
	\end{align*}
	where $\Ric_M(e_i,e_i)\ge-(p-1)$ by Equation~\ref{eq:Riclowerbound}. Equivalently,
	\begin{equation}\label{eq:dimker}
		pq\ge(p-1)k \qquad\implies\qquad q\ge\frac{p-1}{p}k\ge k-1,
	\end{equation}
	which proves that $k\le\min\{p,q+1\}$.
	
	To conclude the proof, we need to prove that $M$ is flat as soon as $k\ge p-1$ or $k=q+1$. In fact, it suffices to prove that $M$ is Ricci-flat: by \cite[Theorem A]{MorianiTrebeschi}, the only Ricci-flat maximal $p$-manifold is flat.
	
	First, assume that $k=q+1$. By Equation \eqref{eq:dimker}, we get 
	\[p(k-1)\ge(p-1)k \qquad\iff\qquad p\le k.\]
	It follows that $M$ is Ricci-flat. 
	
	Finally, assume that $k\ge p-1$. By Theorem~\ref{TheoremB}, $M=\R^k\times M_1$, and the Ricci curvature of $M_1$ must be strictly negative. However, $\dim M_1\le 1$, hence its Ricci curvature must vanish: it follows that $k=p$, that is $M$ is Ricci-flat, concluding the proof.
\end{proof}

\subsection{The main inequality}\label{subsubsec: smoothing aux functions}
We now show that the barrier function $\psi$ associated with the functions $\Phi_k$ satisfies the fundamental inequality that allows us to obtain our main results. Let us briefly recall the construction of $\psi$: start with a base point $x_0$ and unit normal vector $\eta_0$, denote by $\eta$ the (local) vector field obtained by parallel transport of $\eta_0$ along radial geodesics from $x_0\in M$, and define
\[
\psi:=\sum_{i=1}^p\|\II(\eta,e_i)\|^2=\Ric(\eta,\eta)+(p-1)\ .
\]
\begin{proof}[Proof of Lemma \ref{lem:DiffIneqDeltaPsi}]
	We first observe that, by construction of \(\eta\), we have \((\nabla\eta)(x_0)=(\Delta\eta)(x_0)=0\). The next computations will always be carried out pointwise at \(x_0\), which we shall omit from the notation in order not to overload it. The Laplacian of $\psi$ is given by
	\[
	\frac{1}{2}\Delta\psi=\frac{1}{2}\sum_{i,k,l,\alpha}\left(\Delta \II_{ik}^\alpha\II_{il}^\alpha\eta_k\eta_l+\II_{ik}^\alpha\Delta\II_{il}^\alpha\eta_k\eta_l\right)+\frac{1}{2}\sum_m\left(\sum_{i,k,l,\alpha}{\II_{ik,m}^\alpha}{\II_{il,m}^\alpha}\eta_k\eta_l\right)\ ,
	\] 
	where \(\II_{ik,m}^\alpha\) denotes the covariant derivative of \(\II\) in the direction \(e_m\), computed with respect to the connection induced by the Levi--Civita connection $\nt$ of \(g_\Ta\) and by \(\nn\). We observe that the first term on the right-hand side of the equation can be combined after exchanging the indices in the sum, while the second term equals the norm of $\nabla\II(\eta,\cdot)$. Therefore, we obtain 
	\begin{equation}\label{eq: Delta of psi uguale Delta T + grad II}
		\frac{1}{2}\Delta\psi =  \sum_{i,k,l,\alpha} \II_{ik}^\alpha\Delta\II_{il}^\alpha\eta_k\eta_l + \|\nabla\II(\eta,\cdot)\|^2\ . 
	\end{equation} 
	Using the expression for the Laplacian of \(\II\) obtained in Corollary \ref{cor: Laplacian of II in indices}, we have
	\begin{equation}
		\begin{aligned}
			\sum_{i,k,l,\alpha} \II_{ik}^\alpha\Delta\II_{il}^\alpha\eta_k\eta_l  = &-p\sum_{i,l,k,\alpha}\II_{il}^\alpha\II_{ik}^\alpha\eta_k\eta_l+\sum_r\left(\sum_{i,k,\alpha} {\II_{ik}^\alpha}\II_{ir}^\alpha\eta_k\right)\left(\sum_{l,n,\beta} \II_{nl}^\beta\II_{rn}^\beta\eta_l\right) \\
			\label{eq: DeltaII for psi} &+\sum\II_{ik}^\alpha\left(\II_{in}^\beta \II_{rn}^\beta \II_{rl}^\alpha+\II_{il}^\beta \II_{rn}^\beta \II_{rn}^\alpha-2\II_{nl}^\beta \II_{ir}^\beta \II_{rn}^\alpha\right)\eta_k\eta_l\ ,
		\end{aligned}
	\end{equation}
	where the sum in the second line is taken over all indices appearing in the expression. The two terms in the first line of the inequality are easy to simplify. Indeed, the first one is exactly equal to \(-p\psi\). For the second one, after defining
	\[
	b_r:=\sum_{i,k,\alpha}\II_{ik}^\alpha \II_{ir}^\alpha \eta_k\ ,
	\]
	we obtain the following inequality:
	\begin{align*}
		\sum_r\left(\sum_{i,k,\alpha}\II_{ik}^\alpha \II_{ir}^\alpha \eta_k\right)^2=\sum_r b_r^2 & =\left(\sum_r b_r^2\right)\left(\sum_r\eta_r^2\right)&& (\|\eta\|=1) \\&\ge\left(\sum_r b_r\eta_r\right)^2&& \text{(Cauchy--Schwarz inequality)} \\&=\psi^2\ .
	\end{align*}
	In order to further simplify the last term, let \((u_\alpha)_{\alpha=1}^q\) be a local $g_{\No}$-orthonormal basis, then we denote by \(B_{u_\alpha}:\Ta_{x_0}M\to \Ta_{x_0} M\) the linear map defined by \(g_\Ta(B_{u_\alpha} e_i,e_j)=\II_{ij}^\alpha.\) By the properties of \(\II\), the endomorphism \(B_{u_\alpha}\) is traceless and \(g_\Ta\)-symmetric. We define \(w_i:=\II(e_i,\eta)\in\No_{x_0} M\), whose \(\alpha\)-th component is given by \(w_i^\alpha=\sum_k \II_{ik}^\alpha\eta_k.\) Thus we can rewrite the function \({\psi}\) at \(x_0\) as
	\[
	{\psi}(x_0)=\sum_{i,\alpha}(w_i^\alpha)^2=\gt{\eta}{N\eta}, \quad N:=\sum_\alpha (B_{u_\alpha})^2\ .
	\]
	Using the expression of \(w_i^\alpha\), we can rewrite the second line of \eqref{eq: DeltaII for psi} as
	\begin{align*}
		\Theta&:=\sum\II_{ik}^\alpha\left(\II_{in}^\beta \II_{rn}^\beta \II_{rl}^\alpha+\II_{il}^\beta \II_{rn}^\beta \II_{rn}^\alpha-2\II_{nl}^\beta \II_{ir}^\beta \II_{rn}^\alpha\right)\eta_k\eta_l \\ &=\sum\left(w_i^\alpha w_r^\alpha \II_{in}^\beta \II_{rn}^\beta+w_i^\alpha w_i^\beta \II_{in}^\beta \II_{rn}^\beta-2w_i^\alpha w_n^\beta \II_{ir}^\beta \II_{rn}^\alpha\right)\ ,
	\end{align*}
	where again the sum is taken over all indices appearing in the expression. We observe that \(\II_{ir}^\beta \II_{rn}^\alpha=\left(B_{u_\beta} B_{u_\alpha}\right)_{in}\) and \(\II_{in}^\beta \II_{rn}^\beta=\left((B_{u_\beta})^2\right)_{ir}\). Therefore,
	\[\Theta=\sum_{\alpha,\beta}\Big(\underbrace{g(B_{u_\beta} w^\alpha,B_{u_\beta} w^\alpha)}_{=:X}+\underbrace{g(w^\alpha,w^\beta)\operatorname{tr}(B_{u_\alpha} B_{u_\beta})}_{=:Z}-2\underbrace{g(B_{u_\beta} w^\alpha,B_{u_\alpha} w^\beta)}_{=:Y}\Big)\ ,\]
	where \(w^\alpha\in \II_{x_0}M\) is defined by \(w^\alpha:=\sum_i w_i^\alpha e_i.\) As an immediate consequence of this expression, we have
	\begin{align*}
		X-Y&=\sum_{\alpha,\beta}\left(\|B_{u_\beta} w^\alpha\|^2-g(B_{u_\beta} w^\alpha,B_{u_\alpha} w^\beta)\right) \\
		&=\frac{1}{2}\sum_{\alpha,\beta}\left(\|B_{u_\beta} w^\alpha\|^2+\|B_{u_\alpha} w^\beta\|^2-2g(B_{u_\beta} w^\alpha,B_{u_\alpha} w^\beta)\right) \\
		&=\frac{1}{2}\sum_{\alpha,\beta}\|B_{u_\beta} w^\alpha-B_{u_\alpha} w^\beta\|^2\\
		&=\frac{1}{2}\sum_{\alpha,\beta}\|[B_{u_\beta},B_{u_\alpha}]\eta\|^2\ ,
	\end{align*}
	where all the norms appearing in the expression are induced by the positive-definite metrics \(g_\Ta\) and \(-g_\No\). Since \(\Theta = (X-Y) + (Z-Y)\),
	it remains to estimate the latter term. To this end, we shall use the orthogonal decomposition of certain \((0,3)\)-tensors studied in Appendix \ref{appendix A}. We introduce the \((0,3)\)-tensor on \(M\) defined by \(S_{rkl}:=\sum_{\alpha} \II_{rk}^\alpha w_l^\alpha\) and we note that it is symmetric in the first two indices. In order to obtain a tensor which is skew-symmetric in the last two indices, we define \(A_{rkl}:=S_{rkl}-S_{rlk}.\) Then its trace one-form satisfies
	\[\begin{aligned}
		\xi_i:=c(A)(e_i)&=\sum_r A_{rri} \\&=\sum_r\left(S_{rri}-S_{rir}\right) \\&=\sum_\alpha\left(\sum_r (B_{u_\alpha})_{rr}w_i^\alpha\right)-\sum_{r,\alpha}(B_{u_\alpha})_{ri}w_r^\alpha \\&=
		-\sum_{r,k,\alpha}(B_{u_\alpha})_{ri}(B_{u_\alpha})_{rk}\eta_k \\&=-\sum_k N_{ik}\eta_k \\&=-(N\eta)_i\ ,
	\end{aligned}\]
	where we recall that \(N=\sum_\alpha (B_{u_\alpha})^2\). Finally, the term \(Z-Y\) is closely related to the tensor \(A_{rkl}\), as the following computation shows:
	\[
	\begin{aligned}
		Z-Y&=\sum_{i,r,n,\alpha,\beta}\left(w_i^\alpha w_i^\beta \II_{in}^\beta \II_{rn}^\beta-w_i^\alpha w_n^\beta \II_{ir}^\beta \II_{rn}^\alpha\right) \\&=\sum_{r,n,i}(S_{rni})^2-
		S_{rin}S_{rni} \\&=\frac{1}{2}\sum_{r,n,i}(S_{rni}-S_{rin})^2 \\&=\frac{1}{2}\sum_{r,n,i}(A_{rni})^2 \\&=\frac{1}{2}\|A\|^2\ .
	\end{aligned}
	\]  Using Lemma \ref{lem: Orthogonal decomposition (0,3)-tensors} and the explicit expression of the trace one-form \(c(A)\), we obtain
	\[
	Z-Y=\frac{1}{2}\|A\|^2\ge\frac{1}{p-1}\|c(A)\|^2=\frac{1}{p-1}\|N\eta\|^2\ge\frac{1}{p-1}g(\eta,N\eta)^2=\frac{{\psi}^2}{p-1}\ ,
	\]
	where in the last step Cauchy-Schwarz inequality and \(\|\eta\|^2=1\) have been used. Combining all the inequalities obtained above with Equation \eqref{eq: Delta of psi uguale Delta T + grad II}, we conclude that
	\[
	\begin{aligned}
		\Delta{\psi} &\ge -2p{\psi}+2{\psi}^2+\frac{2}{p-1}{\psi}^2 + \|\nabla\II(\eta,\cdot)\|^2 + \|[B_{u_\alpha},B_{u_\beta}]\eta\|^2\\
		& =2p\left(\frac{{\psi}^2}{p-1}-{\psi}\right)+ \|\nabla\II(\eta,\cdot)\|^2 + \|[B_{u_\alpha},B_{u_\beta}]\eta\|^2\ ,
	\end{aligned}
	\]
	which is the desired result. 
	\end{proof}

	\subsection{Gromov-hyperbolicity}
To conclude the section, we investigate the relation between Gromov-hyperbolicity and Ricci curvature of complete maximal $p$-submanifolds in $\Hpq$. Recall that a complete space-like maximal $p$-submanifold $M$ of $\Hpq$ is said to be $\delta$-hyperbolic if the metric space $(M,d_{g_{\mathrm{\Ta}}})$, where $d_{g_{\mathrm{\Ta}}}$ is the distance induced by the Riemannian metric $g_{\mathrm{\Ta}}$, is $\delta$-hyperbolic. Equivalently, every geodesic triangle in $M$ is $\delta$-thin, meaning that each of its sides is contained in the $\delta$-neighbourhood of the union of the other two sides. We now prove the following:

\begin{proposition}
	Let $\delta$ be a positive constant and $p$, $q$ be fixed positive integers with $p\geq 2$. There exists a positive constant $c$ so that the following holds.
	If $M$ is a $\delta$-hyperbolic complete maximal $p$-submanifold in $\Hpq$, then $\Ric_M<-cg$.
\end{proposition}
The proof follows the same strategy of \cite[Proposition F]{MorianiTrebeschi}.
\begin{proof}
	Denote by $\mathcal{M}_\delta$ the space of $\delta$-hyperbolic complete maximal $p$-submanifolds in $\Hpq$. Denote by $c$ the real number defined by
	\[-c=\sup_{M\in\mathcal{M}_\delta}\bigg(\sup_M\big(\Ric_M(x)|_{\Ta^1M\times\Ta^1M}\big)\bigg)\ .\]
	By Theorem \ref{TheoremA}, $c$ is non-negative. By compactness of pointed complete maximal $p$-submanifolds \cite[Theorem 5.1]{SeppiSmithToulisse}, and since the limit of a sequence of $\delta$-hyperbolic spaces under Gromov-Hausdorff convergence is still $\delta$-hyperbolic, this supremum is attained. That is: there is a complete maximal submanifold $M_0\in\mathcal{M}_\delta$ and a unit tangent vector $X$ at $x_0\in M_0$ so that $\Ric_{M_0}(X,X)=-c$.
	
	If $c=0$, by Theorem \ref{TheoremB}, this implies that $M_0$ splits as $M_0'\times \R^k$ where $k$ is a positive integer. Then $M_0$ would not be $\delta$-hyperbolic, leading to a contradiction.
\end{proof}

	\section{Hyperbolic affine hyperspheres}\label{section:affinespheres}
\noindent In this section, we study the Ricci curvature of $n$-dimensional complete hyperbolic affine hyperspheres in $\R^{n+1}$, for $n\geq 2$. We explain how the theory of viscosity solutions, together with the generalised Omori--Yau maximum principle, provides a more direct proof of Calabi's result on the non-positivity of the Ricci tensor of the Blaschke metric (\cite{CalabiCompleteaffinehyperspheres}). Moreover, we show that the isometric decomposition arising in the study of maximal submanifolds in $\Hpq$ also applies in the setting of hyperbolic affine hyperspheres, yielding Calabi product decompositions. This appears to be new in this context and follows from the analytic techniques developed in the present work.

%On the other hand, using the recent result of the second author in \cite{RungiEquiaffineimmersionspseudoRiemannianspaceforms}, hyperbolic affine spheres in \(\mathbb{R}^{n+1}\) can be identified with certain special maximal \(n\)-dimensional space-like immersions into \(\mathbb{H}^{n+1,n}\), whose second fundamental form takes values entirely in the negative-definite part of the normal bundle. \nr{Decidere se metterlo o no}In particular, by proving that maximal \(k\)-dimensional submanifolds of \(\mathbb{H}^{p,q}\) with time-like second fundamental form have non-positive Ricci tensor, we obtain a further alternative proof of Calabi's original result, working directly in the setting of the pseudo-hyperbolic space.
\subsection{Calabi's result}
We begin by briefly introducing hyperbolic affine hyperspheres and the basic ingredients that we will need (see \cite{NomizuSasaki} for more details). We then state Calabi's result and prove it using the recent analytic theory introduced in Section \ref{sec: viscosity solutions}.
\subsubsection{Introducing affine hyperspheres and relative terminology}
Let \(M\) be a smooth \(n\)-manifold and let \(f:M\to\mathbb{R}^{n+1}\) be a locally strongly convex immersion. Let $\xi$ be a transversal vector field for $f$, that is a smooth section of $f^*\Ta\R^{n+1}$ that is transversal to $\Ta M$. Although $f$ may not \emph{a priori} be injective, we define objects on $M$ and thus omit to write $f$, $f^*$ and $f_*$ in the following formul\ae. Denoting by \(D\) the standard flat connection on \(\mathbb{R}^{n+1}\), the corresponding structure equations are, for $X$, $Y\in\Gamma(\Ta M)$:
\[
D_XY=\nabla_XY+h(X,Y)\xi\ ,\qquad D_X\xi=-(SX)+\tau(X)\xi\ ,
\]
where \(\nabla\) is a torsion-free connection on \(\Ta M\), \(h\) is a symmetric \((0,2)\)-tensor on \(\Ta M\), \(S\) is the \emph{affine shape operator}, and \(\tau\) is a \(1\)-form. Among all transversal vector fields, there is a distinguished choice, called the \emph{Blaschke normal}, characterised by \(\tau=0\) and by the condition that the volume form induced by \(\xi\) agrees with the volume form of \(h\). Since the immersion is locally strongly convex, the Blaschke normal can be chosen so that \(h\) is positive definite; the resulting Riemannian metric \(h\) is called the \emph{Blaschke metric}. In particular, \(C:=\nabla h\) is a totally symmetric \((0,3)\)-tensor, called the \emph{Pick tensor}. The immersion is an \emph{affine hypersphere} if \(S=H\operatorname{Id}\) for some constant \(H\), and it is called \emph{hyperbolic} when \(H<0\). After translating its centre to the origin and rescaling so that \(H=-1\), one has \(\xi=f=\) "the position vector field".\\
\emph{We shall always suppose that a hyperbolic affine hypersphere is normalized so that $H=-1$.}\\
In fact, if $h$ is assumed to be complete, then $f$ is an embedding. Hence, for $X$, $Y\in\Gamma(\Ta M)$,
\[
D_XY=\nabla_XY+h(X,Y)\xi\ , \qquad D_X\xi=X\ .
\]

Let \(\nabla^h\) denote the Levi-Civita connection of the Blaschke metric \(h\). The difference tensor \(K:=\nabla-\nabla^h\) can be regarded as a \(1\)-form with values in \(\operatorname{End}(\Ta M)\). It is related to the Pick tensor by
\[ C(X,Y,Z)=(\nabla_X h)(Y,Z)=-2h(K_XY,Z)\ . \]
In what follows, we denote by $R^h$ the Riemann curvature tensor of the Blaschke metric. The feature of hyperbolic affine hyperspheres that is particularly relevant for our purpose is that, although they do not fall within the theory of submanifolds immersed in space forms, the analogue of the Gauss--Codazzi equations they satisfy is remarkably similar to that setting (compare with Theorem~\ref{thm:fundamentalequation}).

\begin{lemma}\label{lem: affine sphere fundamental equations}
Let \(M\subset\mathbb{R}^{n+1}\) be a hyperbolic affine hypersphere, normalized so that \(S=-\operatorname{Id}\). Then, for all \(X,Y,Z\in\Gamma(\Ta M)\), the following
identities hold: \begin{align*}
R^h_{X,Y}Z&=-h(Y,Z)X+h(X,Z)Y-[K_X,K_Y]Z\ ,&&\text{(Gauss)}\\ (\nabla^h_XK)_YZ &=(\nabla^h_YK)_XZ\ , &&\text{(Codazzi)}\\ \operatorname{tr}(K_X)&=0\ . &&\text{(Apolarity)}\end{align*}
\end{lemma}

\begin{proof}
By \cite[Chapter II, Theorem 2.1]{NomizuSasaki}, the curvature tensor of the induced affine connection satisfies 
\[R^\nabla_{X,Y}Z=-h(Y,Z)X+h(X,Z)Y\ .\]
The Gauss equation for \(R^h\) follows from \cite[Chapter II, Proposition 9.1, Equation (9.2)]{NomizuSasaki}. Moreover, the Codazzi equation for \(K\) is given by \cite[Chapter II, Proposition 9.7]{NomizuSasaki}. Finally, the apolarity condition follows from \cite[Chapter II, Theorem 4.3]{NomizuSasaki}.
\end{proof}

\begin{corollary}\label{cor: affine sphere Ricci scalar}
Under the assumptions of the previous lemma, the Ricci and scalar curvatures of the Blaschke metric satisfy \[\operatorname{Ric}_h(X,Y)=-(n-1)h(X,Y)+\operatorname{tr}(K_XK_Y)\ ,\qquad \operatorname{Scal}_h=-n(n-1)+\|K\|_h^2\ .\]
\end{corollary}
\subsubsection{A new proof of Calabi's result}
\begin{theorem}[{\cite[Theorem 5.1]{CalabiCompleteaffinehyperspheres}}]\label{thm: Calabi Ricci negative}
The Ricci tensor of the Blaschke metric of a complete hyperbolic affine hypersphere is negative semi-definite.
\end{theorem}
\begin{proof}
We first show that the scalar curvature is non-positive by using an argument similar to \cite[Theorem A.1]{MorianiTrebeschi}. By \cite[Proposition 10.2]{NomizuSasaki}, the function \(s:=\operatorname{Scal}_h\) satisfies
\[\Delta_h s\geq\frac{2(n+1)}{n(n-1)}s(s+n(n-1))\geq 2(n+1)s\ .\]
By Benzécri's compactness theorem (\cite{Benzecrivarieteslocalementaffineslocalementprojectives}), the action of \(\mathrm{SL}(n+1,\mathbb R)\) on the space of pointed complete hyperbolic affine hyperspheres is co-compact. Since the scalar curvature depends continuously on the pointed affine hypersphere (\cite{BenoistCubicdifferentialsfinitevolumeconvexprojectivesurfaces}), it attains a global maximum at some \((M_0,x_0)\). At this point,
\[ 0\geq\Delta_{h_{M_0}}s(x_0) \geq 2(n+1)s(x_0)\ , \]
which proves that \(s\leq0\).

Now, following Calabi, we introduce the continuous function
\[ \psi(x):=\max_{v\in\Ta_x^1M} \sum_{i=1}^n \|K_ve_i\|_h^2\ . \]
Calabi proved in \cite[Lemma 5.2]{CalabiCompleteaffinehyperspheres} that \begin{equation}\label{eq: psi barrier sense affine spheres} \Delta_h\psi\geq 2(n+1)\left(\frac{\psi^2}{n-1}-\psi\right)\end{equation} in the barrier sense. The approach used by Calabi is the same as the one we recovered in the proof of Lemma \ref{lem:DiffIneqDeltaPsi}, and we therefore do not recall it here. Moreover, Corollary \ref{cor: affine sphere Ricci scalar} and the non-positivity of the scalar curvature imply
\[ \psi\leq\|K\|_h^2\leq n(n-1)\ . \]
We can therefore apply the viscosity Omori--Yau maximum principle (see Corollary \ref{cor: consequence of Omori-Yau}) obtaining
\[ 0\geq(n+1)\left( \frac{(\sup_M\psi)^2}{n-1}-\sup_M\psi \right)\ . \]
Hence \(\psi\leq n-1\), which implies \(\operatorname{Ric}_h\leq0\) by Corollary \ref{cor: affine sphere Ricci scalar} again.
\end{proof}

\begin{remark}
Also in this setting, using the same argument as in Remark \ref{rem: sec non positive maximal submanifolds}, one obtains that if a complete hyperbolic affine hypersphere has parallel Pick tensor, then its sectional curvature is non-positive. Unlike in the case of maximal submanifolds, this result can already be deduced from classification theorems available in the literature; see \cite{HuLocallystronglyconvexaffinehypersurfacesparallelcubicform}. In fact, hyperbolic affine hyperspheres with parallel Pick tensor were classified in terms of symmetric spaces of non-compact type.
\end{remark}

\subsection{New isometric decompositions for hyperbolic affine hyperspheres}\label{sec: isometric decomposition affine spheres}
We now show that the isometric decomposition of Theorem \ref{TheoremB} admits an analogue in the setting of hyperbolic affine hyperspheres. The strategy follows that of Section \ref{sec: proof of Theorem B}. 

\begin{theorem}\label{thm: affine sphere splitting}
Let \(M^n\subset\mathbb{R}^{n+1}\) be a complete hyperbolic affine hypersphere, with Blaschke metric \(h\). Then \(\ker\operatorname{Ric}_h\) is a parallel sub-bundle of \(\Ta M\). Moreover, there exists an isometric decomposition
\[(M,h)\cong(\mathbb{R}^k,g_{\mathrm{flat}})\times(N,h_N),\]
where \(k=\dim\ker\operatorname{Ric}_h\) and \(\operatorname{Ric}_{h_N}<0\).
\end{theorem}
\begin{proof}
	Since the proof is very similar to the one for maximal submanifolds in \(\Hpq\), we only provide details for the points where more differences arise. For any \(k=1,\ldots,n\), we define the function
	\[\Phi_k(x):=\max_{W\in\operatorname{Gr}_k(T_xM)}\operatorname{tr}_h\left(\operatorname{Ric}_h|_{W\times W}\right)\ .\]
	Notice that, by Theorem \ref{thm: Calabi Ricci negative}, we obtain \(\Phi_k\leq0\) for any \(k=1,\dots,n\).  Now fix \(x_0\in M\) and \(\eta_0\in \Ta_{x_0}^1M\). Let \(\eta\) be the local vector field obtained by parallel transport of \(\eta_0\) along geodesics emanating from \(x_0\). Introduce the smooth function
	\[\psi_{(x_0,\eta_0)}(x):=\|K_{\eta_x}\|^2=\sum_{i=1}^n\|K_{\eta_x}({e_i}_x)\|^2\ ,\]
	where \(\left(e_1,\ldots,e_n\right)\) is any local \(h\)-orthonormal frame. With the notation above, the following inequality holds at \(x_0\):
	\begin{equation}\label{eq: inequality viscosity affine spheres}\Delta_h\psi_{(x_0,\eta_0)}(x_0)\geq2(n+1)\left(\frac{\psi_{(x_0,\eta_0)}(x_0)^2}{n-1}-\psi_{(x_0,\eta_0)}(x_0)\right)+2\|\nabla^hK_{\eta_0}\|^2\ .\end{equation}
	This can be obtained as a combination of the estimates in \cite[Lemma 5.2]{CalabiCompleteaffinehyperspheres} and also in \cite[Proposition 3.42]{LiGlobalaffinedifferentialgeometryhypersurfaces}. Together with the straightforward  inequality \(\frac{t^2}{n-1}-t\geq t-(n-1)\), we obtain  \[\Delta_h\Phi_k\geq2(n+1)\Phi_k\]
	in the viscosity sense (see the proof of Lemma \ref{lem:Phi diff ineq}).
	The Viscosity Strong Maximum Principle (Theorem \ref{thm:viscositystrongmaxprinciple}) then shows that
	each \(\Phi_k\) either vanishes identically or is everywhere strictly negative. Consequently, the distribution \(\mathcal D:=\ker\operatorname{Ric}_h\) has constant rank.  We can now prove that \(\mathcal D\) is parallel, in the case it is non-trivial. Let $x_0\in M$ and $\eta_0\in\mathcal D_{x_0}$ be a unit vector, and extend $\eta_0$ locally by parallel transport along geodesics emanating from $x_0$ to the vector field $\eta$. Since $$\operatorname{Ric}_h(\eta,\eta)=-(n-1)+\psi_{(x_0,\eta_0)}$$
	and $\operatorname{Ric}_h\leq 0$, the function
	$\psi_{(x_0,\eta_0)}$ attains its maximum $n-1$ at $x_0$.  Consequently,
	$$0\geq\Delta_h\psi_{(x_0,\eta_0)}(x_0) \geq 2\|\nabla^hK_{\eta_0}\|^2\geq 0
	$$
	and hence $\Delta_h\psi_{(x_0,\eta_0)}(x_0)=0$ and $\nabla^hK_{\eta}(x_0)=0$. Since $\eta$ is obtained by parallel transport along geodesics, we have $\nabla^h\eta(x_0)=0$ and $\Delta_h\eta(x_0)=0$. Therefore
	$$(\Delta_h\operatorname{Ric}_h)(\eta_0,\eta_0)=\Delta_h\psi_{(x_0,\eta_0)}(x_0)=0.$$ Since $x_0$ and $\eta_0$ were arbitrary, the rough Laplacian of $\operatorname{Ric}_h$ vanishes on $\mathcal D$. By the same arguments used in Corollary~\ref{cor:KerRicParallel}, the distribution $\mathcal D$ is parallel. As already mentioned, any complete hyperbolic affine hypersphere is simply connected (\cite{ChengregularityMongeAmpereequationrmdetpartialsp2upartialxsbipartialsxsbjFxu, ChengCompleteaffinehypersurfacescompletenessaffinemetrics}), therefore by de Rham decomposition theorem we get an isometric splitting $$(M,h)\cong(L,h_L)\times(N,h_N),$$
	where $\Ta L=\mathcal D$ and $\Ta N=\mathcal D^\perp$. As a consequence, we have $\operatorname{Ric}_{h_L}=0$ and $\operatorname{Ric}_{h_N}<0$. It only remains to show that the manifold $L$ is a Euclidean space. By the above argument,
	we obtain that $\nabla^hK_X=0$ for every parallel vector field $X\in\Gamma(\Ta L)$. Given that $L$ is totally geodesic in $(M,h)$, the Gauss equation for the Blaschke metric (Lemma \ref{lem: affine sphere fundamental equations}) implies directly that$$\nabla^{h_L}R^{h_L}=0.$$
	In fact, the Riemann curvature tensor of $L$ is obtained just by restricting Gauss equation to $\Ta L$, and moreover all its terms are parallel along $L$. Therefore, $L$ is a complete simply connected locally symmetric space with vanishing Ricci tensor. According to the classification of Riemannian symmetric spaces, $L$ is isometric to a Euclidean space. As a conclusion, we obtain that
	$$(M,h)\cong(\mathbb R^k,g_{Flat})\times(N,h_N),$$
	where $k=\dim\ker\operatorname{Ric}_h$ and $\operatorname{Ric}_{h_N}<0$, concluding the proof.
\end{proof}

\subsection{Relation to Calabi's product}
The aim of this section is to show that the isometric splitting of a complete hyperbolic affine hypersphere obtained in Theorem \ref{thm: affine sphere splitting} is in fact a splitting as a Calabi product, which we now recall.
\subsubsection{Calabi products}
In his original work (\cite[\S 3]{CalabiCompleteaffinehyperspheres}), Calabi introduced a construction that produces a hyperbolic affine hypersphere from two given ones, nowadays known as the \emph{Calabi product}. More precisely, let $f_i:M_i\to\mathbb{R}^{n_i+1}$ be hyperbolic affine hypersphere immersions, for $i=1,2$. The \emph{Calabi product} of $f_1$ and $f_2$ is the immersion $f:M_1\times M_2\times\mathbb{R}\to\mathbb{R}^{n_1+n_2+2}$ defined by
\begin{equation}\label{eq: Calabi product definition}f(p_1,p_2,t):=\left(c_1e^{-\frac{t}{n_1+1}}f_1(p_1),c_2e^{\frac{t}{n_2+1}}f_2(p_2)\right),\end{equation} where $c_1,c_2>0$ are constants. 
The Blaschke metric of the Calabi product is given by \begin{equation}\label{eq: Blaschke metric calabi product}h=c\left((n_1+1)(-H_1)h_1\oplus(n_2+1)(-H_2)h_2\oplus\frac{n_1+n_2+2}{(n_1+1)(n_2+1)}dt^2\right),\end{equation} where $h_i$ and $H_i<0$ denote the Blaschke metric and affine mean curvature of $f_i$,
respectively, and $c>0$ is a constant depending on $c_1$ and $c_2$ (see \cite[Equation (3.3)]{CalabiCompleteaffinehyperspheres}). We observe that the Calabi product can also be defined when one of the factors, say $f_2$, is a zero-dimensional affine hypersphere, that is: a point. In this case, the resulting immersion $f$ is defined on $M_1\times\mathbb{R}$ and is called the \emph{Calabi product of $f_1$ with a point}. In the general case, it is interesting to observe that the Blaschke metric of the Calabi product splits isometrically as a Riemannian product. In particular, if both $f_1$ and $f_2$ are complete, then their Calabi product $f$ is complete as well. Moreover, by Theorem \ref{thm: Calabi Ricci negative}, its Ricci tensor satisfies $\mathrm{Ric}_h\leq 0$. Since the Blaschke metric splits off a Euclidean factor, the vector field tangent to the $\mathbb{R}$-factor lies in the kernel of $\mathrm{Ric}_h$ at every point. We now show that the converse also holds. More precisely, if the Ricci tensor of a complete hyperbolic affine hypersphere admits a non-zero isotropic vector at some point, then the hypersphere arises as the Calabi product of two complete hyperbolic affine hyperspheres. Before proceeding with the proof of the result, we recall two fundamental results that will play a key role in our argument. Both provide characterisations of hyperbolic affine hyperspheres that arise as Calabi products in terms of the properties of their Pick tensors.
\begin{proposition}[{\cite[Theorem 1]{HuCharacterizationsCalabiproducthyperbolicaffinehyperspheres}}]\label{prop: Calabi product in terms of pick tensor 1}
Let $f:M\to\mathbb{R}^{n+1}$ be a hyperbolic affine hypersphere with Blaschke metric $h$, affine mean curvature $H<0$, and Pick tensor $K$. Suppose that there exists an $h$-orthogonal
decomposition $ \Ta M=\mathbb{R}T\oplus\mathcal{P},$ where $T$ is a unit vector field, together with real constants $\lambda_0$ and $\lambda_1$ such that \[K_T(T)=\lambda_0 T\ ,\quad K_T(X)=\lambda_1 X\]
for every $X\in\Gamma(\mathcal{P})$, and $ -H+\lambda_0\lambda_1-\lambda_1^2=0$.
Then $f$ is locally the Calabi product of a hyperbolic affine hypersphere $f_1:M_1\to\mathbb{R}^n$ and a point.
\end{proposition}

\begin{proposition}[{\cite[Theorem 2]{HuCharacterizationsCalabiproducthyperbolicaffinehyperspheres}}]\label{prop: Calabi product in terms of pick tensor 2}
Let $f:M\to\mathbb{R}^{n+1}$ be a hyperbolic affine hypersphere with Blaschke metric $h$, affine mean curvature $H<0$, and Pick tensor $K$. Suppose that there exists an $h$-orthogonal decomposition $\Ta M=\mathbb{R}T\oplus\mathcal{P}_1\oplus\mathcal{P}_2,$
where $T$ is a unit vector field and $\dim\mathcal{P}_i=n_i\geq 1$, with $n=n_1+n_2+1$. Assume that there exist real constants $\lambda_0$, $\lambda_1$, and $\lambda_2$ such that
\[\begin{aligned}K_T(T)&=\lambda_0 T\ ,\quad K_T(X)=\lambda_1 X\ ,\\ K_T(Y)&=\lambda_2 Y\ ,\quad	K_X(Y)=0\ ,
\end{aligned}\]
for every $X\in\Gamma(\mathcal{P}_1)$ and $Y\in\Gamma(\mathcal{P}_2)$, and that
$$\lambda_0=\lambda_1+\lambda_2\ ,\quad\lambda_1\lambda_2=H\ .$$
Then $f$ is locally the Calabi product of two hyperbolic affine hyperspheres $f_i:M_i^{n_i}\to\mathbb{R}^{n_i+1}$, for $i=1,2.$
\end{proposition}
\begin{remark}
Although the decompositions in \cite{HuCharacterizationsCalabiproducthyperbolicaffinehyperspheres} are obtained locally, in the setting of interest to us, namely when the Blaschke metric is complete, fundamental results of Cheng--Yau (\cite{ChengregularityMongeAmpereequationrmdetpartialsp2upartialxsbipartialsxsbjFxu, ChengCompleteaffinehypersurfacescompletenessaffinemetrics}) imply that the underlying manifold is simply connected. Consequently, the parallel distributions arising in the proofs (see \cite[Lemma 4]{HuCharacterizationsCalabiproducthyperbolicaffinehyperspheres} and the discussion immediately following it) yield a global isometric splitting by the de Rham decomposition theorem. Moreover, the explicit formulas for the immersions of the factors given in \cite[Equations (10) and (13)]{HuCharacterizationsCalabiproducthyperbolicaffinehyperspheres} extend globally.
\end{remark}
\subsubsection{Decomposition of affine hyperspheres as Calabi products} 

We recall two trivial yet crucial facts that will be used in the proof of Theorem~\ref{TheoremDnouveau}:
	\begin{remark}\label{rem:parallelimplieskernel}
		If $Z\in\Gamma(\Ta M)$ is a (local) parallel vector field, then $Z$ belongs to $\ker\Ric_M$. Indeed, since $\nabla Z=0$, we have
		\[R^\nabla_{X,Y}Z=\nabla_X\nabla_Y Z-\nabla_Y\nabla_X Z-\nabla_{[X,Y]} Z=0,\]
		and the conclusion follows.
	\end{remark}
\begin{lemma}\label{lem:normeigen}
	Let $\left(V,\langle\cdot,\cdot\rangle \right)$ be a finite dimensional Euclidean vector space, and let $B\colon V\times V\to V$ be a symmetric bilinear map such that $B(v,\cdot)$ is a symmetric endomorphism, for any $v\in V$. Then, there exists a unit vector $v_0$ so that 
	\[\|B(v_0,v_0)\|=\max_{v,w\in V\setminus \{0\}}\frac{\|B(v,w)\|}{\|v\|\cdot\|w\|}=:\|B\|\ ,\]
	and such that
	\[B(v_0,v_0)=\pm\|B\|v_0.\]
	\end{lemma}
	\begin{lemma}%\label{lem:normeigen}
		Let $\left(V,\langle\cdot,\cdot\rangle \right)$ be a finite dimensional Euclidean vector space, and let $K\colon V\times V\to V$ be a symmetric bilinear map such that $T(v,w,z):=\pr{K(v,w),z}$ is totally symmetric. Then, there exists a unit vector $v_0$ so that 
		\[\|K(v_0,v_0)\|=\max_{v,w\in V\setminus \{0\}}\frac{\|K(v,w)\|}{\|v\|\cdot\|w\|}=:\|K\|\ ,\]
		and such that
		\[K(v_0,v_0)=\pm\|K\|v_0.\]
	\end{lemma}
	The proof of this lemma is a consequence of Banach Theorem on symmetric multilinear forms. For the reader's convenience, we included an \textit{ad hoc} proof for three-linear forms in the appendix (see Lemma~\ref{lem:banach}).
	\begin{comment}
\begin{proof}
	Let us take $v_0$ and $w_0$ two unitary vectors such that:
	\[\|B(v_0,w_0)\|=\max_{v,w\in V\setminus\{0\}}\frac{\|B(v,w)\|}{\|w\|\|v\|}\ .\]
	Since $B$ is totally symmetric, the linear map $B_{v_0}(\cdot):=B(v_0,\cdot)$ is a symmetric endomorphism, hence diagonalizable. It follows that its operator norm equals its biggest eigenvalue in absolute value, thus taking an eigen-vector $w_0$ for this eigen-value we obtain
	\[ B_{v_0}(w_0)=\lambda w_0 = \pm\|B\|w_0\ ,\quad |\lambda|=\max\{\mbox{absolute values of the eigenvalues of }B_{v_0}\}\ .\]
	
	\am{ho fermato qui, non riesco a finire}By construction, $\|B_{v_0}\|\le\|B\|=\|B_{v_0}(w_0)\|$, that is $w_0$ realizes the norm of $B_{v_0}$. It follows that
	\[B(v_0,w_0)=B_{v_0}(w_0)=\pm\|B_{v_0}\|w_0=\pm\|B\|w_0,\]
	that is $w_0$ and $B(v_0,w_0)$ are colinear.
	
	By symmetry, the same argument holds for $B_{w_0}(\cdot):=B(w_0,\cdot)$, namely $v_0$ and $B(v_0,w_0)$ are colinear. This concludes the proof: indeed, since $v_0$ and $w_0$ are colinear and unitary, $w_0=\pm v_0$, hence by bilinearity, the conclusion follows.
	\end{proof}
\end{comment}
\begin{reptheoremABC}{TheoremDnouveau}
Let $M\subset\mathbb{R}^{n+1}$ be a complete hyperbolic affine hypersphere with Blaschke metric $h$ and let $k:=\dim(\ker\Ric_h)$. Then $M$ decomposes as the Calabi product of $k+1$ complete hyperbolic affine hyperspheres $(M_0,h_0),\ldots, (M_k,h_k)$, some of which may be points, with $\Ric_{h_0\oplus\ldots\oplus h_k}<0$.
\end{reptheoremABC}
\begin{remark}
	This decomposition recovers the decomposition of Theorem \ref{thm: affine sphere splitting}. Indeed, $M$ is shown to be isometric to $\R^k\times M_0\times\ldots\times M_k$, where $\R^k$ appears in the Calabi product construction.
\end{remark}

\begin{proof}
	Following our normalization, $M$ has affine mean curvature $H$ equal to $-1$. As explained in Section \ref{sec: isometric decomposition affine spheres} (see Theorem~\ref{thm: affine sphere splitting}), the existence of a non-zero isotropic vector for the Ricci tensor at some point yields an isometric splitting $(M,h)\cong (N,h_N)\times (\mathbb{R}^k,g_{\mathrm{Flat}}),$ where $\mathrm{Ric}_{h_N}<0$ and the Euclidean factor $\mathbb{E}^k:=(\mathbb{R}^k,g_{\mathrm{Flat}})$ is a maximal integral manifold of the distribution $\mathcal{D}=\ker(\mathrm{Ric}_h)$. 
	
	Denote by $V$ the vector space of parallel sections of $\Ta M$. By Remark~\ref{rem:parallelimplieskernel}, $V$ is contained in  $\Gamma\left(\ker(\Ric_h)\right)$. It follows that $V$ is canonically isomorphic to $\left(\ker\left(\Ric_h\right)\right)_x$, for any $x\in M$, hence it is a Euclidean vector space equipped with the restriction of $h_x$ to $\ker\left(\Ric_h\right)_x$. Indeed, if $x$ and $y$ are two points of $M$ then the parallel transport, restricted to $V$, from $x$ to $y$ is uniquely defined and is an $h$-isometry.
	
	For any pair of parallel sections $T$, $S\in V$, $K_T(S)$ is parallel as well by \eqref{eq: inequality viscosity affine spheres}. In other words, $K$ induces the totally symmetric bilinear map
	\begin{align*}
		K : V\times V & \longrightarrow V\\
		(T,S) & \longmapsto K_T S\ .
	\end{align*}
	
	By Lemma~\ref{lem:normeigen}, there exists a parallel section $T\in V$ such that $K_T T=\lambda_0 T$, for $\lambda_0$ the norm of $K$. Since $K_T$ is parallel, the rest of the proof will be carried on pointwise. Since $K_T T=\lambda_0 T$, the vector $T\in V$ is an eigenvector for the symmetric endomorphism $K_T\colon\Ta_{x_0}\R^k\to\Ta_{x_0}\R^k$ (where we identified $V\simeq\Ta _{x_0}\R^k$), hence also for the symmetric endomorphism $K_T\colon\Ta_{x_0}M\to\Ta_{x_0}M$. As a consequence, $K_T$ preserves the orthogonal complement of $T$ inside $\Ta_{x_0}M$.
	
	For every $X$ orthogonal to $T$, by Gauss equation in Lemma \ref{lem: affine sphere fundamental equations}, we have
	\begin{align*}
		0=R^h(T,X)T&=h(T,T)X-h(X,T)T-[K_T,K_X]T\\
		&=X-K_TK_X(T)+K_XK_T(T)\\
		&=X-K_TK_X(T)+\lambda_0 K_X(T)\ .
	\end{align*}
	From this equation, and using that $K$ is totally symmetric, we have
	\begin{equation}\label{eq: quadratic equation pick tensor}
		(K_T)^2(X)-\lambda_0 K_T(X)-X=0\ .
	\end{equation}
	In other words, the characteristic polynomial of $K_T$, restricted to $T^\perp$, divides the polynomial $p(t):=t^2-\lambda_0t-1$, whose roots satisfy $\lambda_1+\lambda_2=\lambda_0$ and $\lambda_1\lambda_2=-1$. In particular, the triple $(\lambda_0,\lambda_1,\lambda_2)$ meets the conditions of both Propositions~\ref{prop: Calabi product in terms of pick tensor 1} and ~\ref{prop: Calabi product in terms of pick tensor 2}. Therefore, the eigen-distributions
	\[\mathcal P_i:=\ker\left(K_T-\lambda_i\operatorname{Id}\right)\]
	form a parallel orthogonal decomposition of $T^\perp$ since $K_T$ is parallel.
	
	If one of the two distributions is trivial, we can already apply Proposition \ref{prop: Calabi product in terms of pick tensor 1} and obtain the conclusion that $M$ is a Calabi product with a point. If, on the other hand, both distributions are non-trivial, in order to apply Proposition \ref{prop: Calabi product in terms of pick tensor 2}, it remains only to show that $K_{X_1}(X_2)=0$ for arbitrary $X_i\in\Gamma(\mathcal P_i)$, $i=1,2$. To this end, let $X_i\in\Gamma(\mathcal P_i)$ for $i=1,2$. Since $T$ is parallel, $R^h(X,Y)T=0$ for every vector fields $X$ and $Y$. Using the symmetries of the Riemann curvature tensor together with the Gauss equation in Lemma \ref{lem: affine sphere fundamental equations}, we obtain $$0=R^h(T,X_1)X_2=-h(X_1,X_2)T+h(T,X_2)X_1-[K_T,K_{X_1}]X_2,$$ and hence $[K_T,K_{X_1}]X_2=0$. Expanding the commutator and using $K_T(X_2)=\lambda_2X_2$, we deduce that $K_{X_1}X_2\in\Gamma(\mathcal P_2)$. Repeating the same argument with $X_1$ and $X_2$ interchanged gives $K_{X_2}X_1\in\Gamma(\mathcal P_1)$. By symmetry of the Pick tensor, $K_{X_2}X_1=K_{X_1}X_2$. Since $\mathcal P_1\cap \mathcal P_2=\{0\}$, it follows that $K_{X_1}X_2=0$.
	
	Finally, we get that $M$ is the Calabi product of two complete hyperbolic affine hyperspheres $M'$ and $M''$, with $M''$ possibly a point, and thus the isometric decomposition $M=\R\times M'\times M''$. If $\ker\Ric_h|_{\Ta(M'\times M'')}$ is non-trivial, then $\ker\Ric_h|_{\Ta M'}$ or $\ker\Ric_h|_{\Ta M''}$ is non-trivial, and we can iterate the same argument to $M'$ or $M''$, until we get a Calabi product
	\[M=\R^k\times M_0\times \ldots\times M_k\ ,\]
	where $k=\dim\ker\Ric_h$ and $M_0,\ldots,M_k$ are hyperbolic affine hyperspheres with $\Ric_{h_0\oplus\ldots\oplus h_k}<0$. Remark that some of the $M_i$'s may be points. 
 \end{proof}	

\begin{remark}
As in Corollary \ref{CorollaryC}, we have the following dichotomy: either $k\le n-2$ or $M$ is flat and is obtained as the Calabi product of $n+1$ points, hence it is affinely equivalent to the \c{T}i\c{t}eica hyper-surface (\cite{Tzitzeicanouvelleclassesurfaces, Tzitzeicanouvelleclassesurfaces2emePartie}) given by
\[\Big\{(x_1,\dots,x_n+1)\in \R^{n+1} \ \Big| \ \prod_{i=1}^{n+1}x_i=c>0, \ x_i>0 \text{ for any } i\Big\}.\]
\end{remark}

\noindent Another interesting observation is that the eigenvalues $\lambda_1$ and $\lambda_2$ appearing in the proof, associated with the endomorphism $K_{T_0}$, can be computed explicitly in terms of the dimensions of $\mathcal P_1$ and $\mathcal P_2$, which we denote by $n_1$ and $n_2$, respectively. Indeed, using the apolarity condition for the Pick tensor from Lemma \ref{lem: affine sphere fundamental equations}, we have $\operatorname{tr}(K_{T_0})=0$, and hence $\alpha+n_1\lambda_1+n_2\lambda_2=0$. Combining this identity with $\alpha=\lambda_1+\lambda_2$ and $\lambda_1\lambda_2=-1$, we obtain $$\lambda_1=\sqrt{\frac{n_2+1}{n_1+1}},\qquad\lambda_2=-\sqrt{\frac{n_1+1}{n_2+1}}.$$

\subsection{Irreducibility of the cone in terms of Ricci curvature}\label{sec: irreducible cone}
The main goal of this section is to show that Theorem \ref{TheoremDnouveau} can be reinterpreted as a relation between the sign of the Ricci tensor of a complete hyperbolic affine hypersphere and a decomposability property of the asymptotic cone and projective domain. We start by recalling how to relate hyperbolic affine hyperspheres, properly convex cones and properly convex projective domains. Then we recall Sasaki's Theorem concerning the decomposability of the cone associated with Calabi products. Finally, we apply this to our Calabi decomposition theorem.
\subsubsection{Properly convex cones and properly convex projective domains}
An open convex cone $\mathcal C\subset\mathbb{R}^{n+1}$ is called \emph{properly convex} if its closure contains no non-trivial linear subspace, equivalently if $\overline{\mathcal C}\cap(-\overline{\mathcal C})=\{0\}$. Its projectivisation $\Omega=\mathbb{P}(\mathcal C)\subset\mathbb{RP}^n$ is a properly convex domain, meaning that it is convex and bounded in some affine chart. Conversely, every properly convex domain $\Omega\subset\mathbb{RP}^n$ arises as the projectivization of a properly convex open cone, uniquely determined up to sign.

The fundamental theorem of Cheng-Yau (\cite{ChengregularityMongeAmpereequationrmdetpartialsp2upartialxsbipartialsxsbjFxu, ChengCompleteaffinehypersurfacescompletenessaffinemetrics}, see also \cite{SasakiHyperbolicaffinehyperspheresa,GigenaconjectureCalabia,LiCalabiconjecturehyperbolicaffinehyperspheresa, LiCalabiconjecturehyperbolicaffinehyperspheresII}) shows that:
\begin{itemize}
	\item a complete hyperbolic affine hypersphere in $\R^{n+1}$ is asymptotic to a properly convex cone $\mathcal C\subset\R^{n+1}$,
	\item given a properly convex cone $\mathcal C$, there exists a unique (up to homothety) complete hyperbolic affine hypersphere in $\R^{n+1}$ asymptotic to $\mathcal{C}$.
\end{itemize}

By projectivising a properly convex cone $\mathcal{C}\subset\R^{n+1}$, one obtains a properly convex domain $\Omega\subset\mathbb{RP}^n$ which is diffeomorphic to the affine hypersphere bounding $\partial\mathcal{C}$.

\subsubsection{Decomposition of properly convex cones and domains}
A properly convex cone $\mathcal C$ is called \emph{irreducible} (or \emph{indecomposable}) if there is no non-trivial decomposition $\mathbb{R}^{n+1}=V_1\oplus V_2$ such that $\mathcal C=C_1 + \mathcal C_2$, where $\mathcal C_i\subset V_i$ are properly convex open cones (see \cite[\S 2.5]{BenoistConvexesdivisiblesIII} for more details). Equivalently, $\Omega=\mathbb{P}(\mathcal C)$ is irreducible if it cannot be expressed as a non-trivial projective join of properly convex subsets of complementary projective subspaces\footnote{The projective join $\Omega_1 * \Omega_2$ is the projectivisation of the product cone $\mathcal C_1 + \mathcal C_2$, where $\mathcal C_i$ is the properly convex cone associated with $\Omega_i$.}. Notice that a properly convex domain is considered reducible even when one of the factors in its projective join decomposition is a single point. Indeed, if $\Omega=\Omega_1*\{p\}$, then the associated cone splits as $\mathcal C_\Omega=C_{\Omega_1}+\mathbb{R}_{>0}$, which is a non-trivial decomposition.

We recall a result of Sasaki (\cite[Proposition 3]{SasakiHyperbolicaffinehyperspheresa}), saying that the properly convex cone of a Calabi product is reducible. Recall that we normalize hyperbolic affine hyperspheres so that $H=-1$. By uniqueness in Cheng-Yau theorem, the converse also holds.
\begin{proposition}\label{prop:sasaki}
	Let $M$ be a complete hyperbolic affine hypersphere in $\R^{n+1}$ asymptotic to the properly convex cone $\mathcal{C}$. If $M$ splits as a Calabi product of the complete hyperbolic affine hyperspheres $M_1$ and $M_2$, asymptotic to $\mathcal{C}_1$ and $\mathcal{C}_2$, respectively, then
	\[\mathcal{C}=\mathcal{C}_1+\mathcal{C}_2\ .\]
	Reciprocally, if $\mathcal{C}=\mathcal{C}_1+\mathcal{C}_2$, then $M$ is the Calabi product of the complete hyperbolic affine hyperspheres $M_i$ asymptotic to $\mathcal{C}_i$, respectively.
\end{proposition}
\begin{proof}
	The first part is \cite[Proposition 3]{SasakiHyperbolicaffinehyperspheresa}. For the converse, the Calabi product $\tilde{M}$ of the complete hyperbolic affine hyperspheres $M_i$ asymptotic to $\mathcal{C}_i$, respectively, is a complete hyperbolic affine hypersphere asymptotic to $\mathcal{C}$. By uniqueness in Cheng-Yau theorem, $\tilde{M}=M$.
\end{proof}

\subsubsection{Application of Theorem \ref{TheoremDnouveau}}
We now prove the following.
\begin{reptheoremABC}{TheoremE}
Let $M\subset\mathbb{R}^{n+1}$ be a complete hyperbolic affine hypersphere with Blaschke metric $h$, let $\mathcal C\subset\mathbb{R}^{n+1}$ be its associated properly convex open cone and let $k:=\dim\operatorname{Ker}(\Ric_h)$. Then $\mathcal C$ decomposes as a direct product of $k+1$
irreducible properly convex open cones.
\end{reptheoremABC}
\begin{proof}
	By Theorem \ref{TheoremDnouveau}, $M$ decomposes as a Calabi product of $k+1$ complete hyperbolic affine hyperspheres $M_i$, some of which may be points, where $k=\dim(\ker\Ric_h)$. Thus, denoting by $\mathcal{C}_i$ the open convex cones corresponding to each $M_i$, we have by Proposition \ref{prop:sasaki}:
	\[\mathcal{C}=\mathcal{C}_0+\ldots+\mathcal{C}_k\ .\]
	Moreover, each $\mathcal{C}_i$ is irreducible. Otherwise, by the converse part in Proposition \ref{prop:sasaki}, $M$ would decompose as a Calabi product of more than $k$ affine hyperspheres, contradicting the fact that $k=\dim\ker\Ric_M$.
\end{proof}
We can restate this result as an indecomposability result as follows.
\begin{corollary}
Let $M\subset\R^{n+1}$ be a complete hyperbolic affine hypersphere with Blaschke metric $h$ and let $\mathcal C\subset\R^{n+1}$ be its associated properly convex open cone. Then the following are equivalent:
\begin{enumerate}
\item the Ricci tensor $\Ric_h$ is negative definite,
\item the cone $\mathcal C$ is irreducible,
\item the properly convex domain $\Omega=\mathbb{P}(\mathcal C)$ is irreducible.
\end{enumerate}
\end{corollary}

\begin{remark}
When the convex domain $\Omega$ is \emph{divisible}, namely when there exists a discrete subgroup $\Gamma<\mathrm{PGL}(n+1,\mathbb{R})$ acting properly discontinuously and co-compactly on $\Omega$, one obtains a stronger result: $\Omega$ is irreducible if and only if the Ricci curvature of the Blaschke metric is uniformly negative, namely there exists $\varepsilon>0$ such that $\operatorname{Ric}_h\leq -\varepsilon h$ on all of $\Omega$. This result was obtained independently by Tamburelli \cite[Theorem D]{TamburelliPositivitysimplicialvolumeconvexprojectivemanifolds}.
\end{remark}

\begin{comment}
	contenuto...

Let $M$ be an hyperbolic affine hypersphere in $\R^{n+1}$. Denote by $g$ the affine metric and by $\nabla$ the Blaschke connection. The Pick tensor is defined in the following way:
\[
	K_X Y := \nabla^g_X Y-\nabla_X Y\quad\mbox{and}\quad C(X,Y,Z):=g(K_X Y,Z)\ .
\]
Then we have (Proposition 1.3.5 Alex's survey):
\begin{equation}\label{eq GR affine spheres}
	g(R^g_{X,Y}Z_1,Z_2) = -[g(Y,Z_1)g(X,Z_2)-g(X,Z_1)g(Y,Z_2)] - g(K_YZ_1,K_XZ_2)+g(K_XZ_1,K_YZ_2)\ ,
\end{equation}
and
\begin{equation}\label{eq C affinesphere}
	d^{\nabla^g}K=0\ .
\end{equation}

\subsubsection{Affine spheres in our paradigm}

The sixtuple $(M,g,\E,h,\nabla^\E,T) := (M,h,\Ta M,h,\nabla,K)$ satisfies all the conditions of Theorem \ref{ ?? }. Indeed, $K$ is symmetric and traceless, Equation \eqref{eq GR affine spheres} implies both \ref{eqGauss} and \ref{eqRicci} and Equation \eqref{eq C affinesphere} implies \ref{eqCodazzi}.
\end{comment}

	%\input{sec.tex}
	\appendix

\section{Two technical results}\label{appendix A}
\subsection{Orthogonal decomposition of \((0,3)\) tensors}

Let \((M,g)\) be an \(n\)-dimensional Riemannian manifold, with \(n\ge 2\), and let
\(A\in \Gamma(\Ta^*M\otimes\Lambda^2\Ta^*M)\). Thus \(A\) is a \((0,3)\)-tensor satisfying
\(A(Y,Z,W)=-A(Y,W,Z)\) for all \(Y,Z,W\in\Gamma(\Ta M)\). We define the trace one-form of \(A\) by
\[
c(A)(W):=\sum_{i=1}^n A(e_i,e_i,W),
\]
where \(\{e_1,\dots,e_n\}\) is any local \(g\)-orthonormal frame. This definition is independent of the chosen orthonormal frame. The trace part of \(A\) is the tensor \(A^{\mathrm{tr}}\in\Gamma(\Ta^*M\otimes\Lambda^2\Ta^*M)\) defined by
\[A^{\mathrm{tr}}(Y,Z,W)
:=\frac{1}{n-1}\big(g(Y,Z)c(A)(W)-g(Y,W)c(A)(Z)\big),\]
and it satisfies
\(\sum_{i=1}^n A^{\mathrm{tr}}(e_i,e_i,W)=c(A)(W).\) We then define the traceless part of \(A\) by
\(
A_0:=A-A^{\mathrm{tr}},
\) which is characterised by the condition
\[
\sum_{i=1}^n A_0(e_i,e_i,W)=0
\]
for every vector field \(W\). What is peculiar about this decomposition is that it is orthogonal with respect to the tensor norm \[  || A||^2:=\sum_{i,j,k}^n (A_{ijk})^2,\quad A_{ijk}:=A(e_i,e_j,e_k),   \] where \(\{e_1,\dots,e_n\}\) is a \(g\)-orthonormal local basis. 

\begin{lemma}\label{lem: Orthogonal decomposition (0,3)-tensors}
With the notation introduced above, the decomposition \(A=A^{\mathrm{tr}}+A_0\) is orthogonal with respect to the tensor norm induced by \(g\), that is:
\[\|A\|^2=\|A^{\mathrm{tr}}\|^2+\|A_0\|^2\ .\]
\end{lemma}

\begin{proof}
The statement is pointwise, so we fix a point of \(X\) and choose a local \(g\)-orthonormal frame \(\{e_1,\dots,e_n\}\) at that point. Let us define \(A_{ijk}:=A(e_i,e_j,e_k)\) and \(c_k:=c(A)(e_k)=\sum_i A_{iik}\). Since \(A\in \Gamma\big(\Ta^*M\otimes\Lambda^2\Ta^*M\big)\), we have \(A_{ijk}=-A_{ikj}\). Moreover, by definition, \((A^{\mathrm{tr}})_{ijk}=\frac{1}{n-1}\big(\delta_{ij}c_k-\delta_{ik}c_j\big)\). We first compute
\[
\begin{aligned}
\langle A^{\mathrm{tr}},A\rangle&=\sum_{i,j,k}(A^{\mathrm{tr}})_{ijk}A_{ijk}\\&=\frac{1}{n-1}\sum_{i,j,k}\big(\delta_{ij}c_k-\delta_{ik}c_j\big)A_{ijk} \\&=\frac{1}{n-1}\left(\sum_{i,k}c_k A_{iik}-\sum_{i,j}c_j A_{iji}\right).\end{aligned}
\]
The first term can be simplified as
\[
\sum_{i,k}c_k A_{iik}=\sum_k c_k\sum_i A_{iik}=\sum_k c_k^2=\|c(A)\|^2.
\]
For the second term, using the skew-symmetry in the last two indices, namely\(A_{iji}=-A_{iij}\), it follows that \(\langle A^{\mathrm{tr}},A\rangle=\frac{2}{n-1}\|c(A)\|^2\). On the other hand,
\[\begin{aligned}
\|A^{\mathrm{tr}}\|^2&=\frac{1}{(n-1)^2}\sum_{i,j,k}\big(\delta_{ij}c_k-\delta_{ik}c_j\big)^2 \\&=\frac{1}{(n-1)^2}\left(n\|c(A)\|^2+n\|c(A)\|^2-2\|c(A)\|^2\right) \\
&=\frac{2}{n-1}\|c(A)\|^2.\end{aligned}
\]
Thus \(\langle A^{\mathrm{tr}},A\rangle=\|A^{\mathrm{tr}}\|^2\). Since \(A^0=A-A^{\mathrm{tr}}\), we conclude that
\[
\langle A^{\mathrm{tr}},A_0\rangle=\langle A^{\mathrm{tr}},A\rangle-\|A^{\mathrm{tr}}\|^2=0.
\]
Hence the decomposition is orthogonal, and consequently \(\|A\|^2=\|A^{\mathrm{tr}}\|^2+\|A_0\|^2\).
\end{proof}

\subsection{Banach Theorem on symmetric multilinear forms}
This theorem holds in great generality: in \cite{banachforms}, it is proved for $k$-totally symmetric tensor on infinite-dimensional Hilbert spaces. We give here a self-contained proof for $k=3$, on finite dimensional vector spaces.
\begin{lemma}\label{lem:banach}
	Let $\left(V,\langle\cdot,\cdot\rangle \right)$ be a finite dimensional Euclidean vector space, and let $f\colon V\times V\to V$ be a bilinear map such that $T(v,w,z):=\pr{f(v,w),z}$ is totally symmetric. Then, there exists a unit vector $v_0$ so that 
	\[\|f(v_0,v_0)\|=\max_{v,w\in V\setminus \{0\}}\frac{\|f(v,w)\|}{\|v\|\cdot\|w\|}=:\|f\|\ ,\]
	and such that
	\[f(v_0,v_0)=\pm\|f\|v_0\ .\]
\end{lemma}
	\begin{proof}
		Denote by 
		\begin{align*}
		\|T\|_3&:=\max_{v,w,z\in V\setminus \{0\}}\frac{|T(v,w,z)|}{\|v\|\cdot\|w\|\cdot\|z\|}=\|f\|\ ;\\
		\|T\|_2&:=\max_{v,w\in V\setminus \{0\}}\frac{|T(v,w,w)|}{\|v\|\cdot\|w\|^2}\ ;\\
		\|T\|_1&:=\max_{v\in V\setminus \{0\}}\frac{|T(w,w,w)|}{\|w\|^3}\ .
		\end{align*}
		Clearly, $\|f\|=\|T\|_3\ge\|T\|_2\ge\|T\|_1$, and we need to prove that they coincide.
		
		First, let us prove $\|T\|_3\le\|T\|_2$: let $v,w$ and $z$ be three unit vectors realizing $\|T\|_3$. Indeed, since $T$ is totally symmetric, the linear map $f_{v}(\cdot):=f(v,\cdot)$ is a symmetric endomorphism, hence diagonalizable. It follows that its operator norm equals its biggest eigenvalue in absolute value, thus $w$ can be chosen to be an eigen-vector, namely $z=w$.
		
		To prove that $\|T\|_2\le\|T\|_1$, the idea is the following: take the pair $(v,w)$ of unit vectors maximizing the scalar product $\pr{v,w}$ among those attaining $\|T\|_2$. We claim that
		\begin{equation}\label{eq:claimT}
			\left|T\left(v,v+w,v+w\right)\right|=\|T\|_2\|v+w\|^2\ ,
		\end{equation}
		that is the normalized triple $\left(v,\frac{v+w}{\|v+w\|},\frac{v+w}{\|v+w\|}\right)$ realizes $\|T\|_2$ as well. Since
		\[\pr{v,\frac{v+w}{\|v+w\|}}=\sqrt{\frac{1+\pr{v,w}}{2}}\ ,\] 
		and $2t^2\le 1+t$ over $[0,1]$, we conclude that
		\[\pr{v,w}\le\pr{v,\frac{v+w}{\|v+w\|}}\ ,\]
		with equality if and only if $\pr{v,w}=1$. Therefore $v=w$, that is $\|T\|_2\le\|T\|_1$, since by construction the pair $(v,w)$ maximizes the scalar product among pairs of unit vector realizing $\|T\|_2$.
		
		To prove the claim, it suffices to use the polarisation of a symmetric bilinear form, that is
		\[2f(v,w)=f(v+w,v+w)-f(v,v)-f(w,w)\ .\]
		It follows that
		\[4T(v,v,w)=T(v,v+w,v+w)-T(v,v-w,v-w)\ .\]
		Use that $|T(v,v,w)|=\|T\|_2$ and $|T(v,v-w,v-w)|\le\|T\|_2 \|v-w\|^2$ to get
		\begin{align*}
			|T(v,v+w,v+w)|&\ge4|T(v,v,w)|-|T(v,v-w,v-w)|\\
			&\ge\|T\|_2\left(4-\|v\|^2-\|w\|^2+2\pr{v,w}\right)\\
			&=\|T\|_2\left(2+\pr{v,w}\right)=\|T\|_2\left(\|v\|^2+\|w\|^2+\pr{v,w}\right)=\|T\|_2\|v+w\|^2\ ,
		\end{align*}
		which corresponds to Equation \eqref{eq:claimT}: this proves the claim and concludes the proof.
	\end{proof}
	
	%\newpage
	\bibliographystyle{amsalpha}
	\bibliography{ricci.bib}	
\end{document}